\documentclass[11pt]{amsart}

\usepackage{amsmath,amssymb,amsthm}
\usepackage{tikz}
\usepackage{comment}
\usepackage[all]{xy}
\usepackage{hyperref}
\usepackage{geometry}

\theoremstyle{plain}
\newtheorem{thm}{Theorem}[section]
\newtheorem{lem}[thm]{Lemma}
\newtheorem{prop}[thm]{Proposition}
\newtheorem{cor}[thm]{Corollary}

\theoremstyle{definition}
\newtheorem{defi}[thm]{Definition}
\newtheorem{ex}[thm]{Example}

\theoremstyle{remark}
\newtheorem{rem}[thm]{Remark}

\newcommand{\Zb}{\mathbb{Z}}
\newcommand{\Rb}{\mathbb{R}}
\newcommand{\Ac}{\mathcal{A}}
\newcommand{\Fc}{\mathcal{F}}
\newcommand{\Hc}{\mathcal{H}}
\newcommand{\Kc}{\mathcal{K}}
\newcommand{\Pc}{\mathcal{P}}
\newcommand{\Wc}{\mathcal{W}}
\DeclareMathOperator{\Hom}{Hom}
\DeclareMathOperator{\Fix}{Fix}
\DeclareMathOperator{\id}{id}
\DeclareMathOperator{\sgn}{sgn}
\DeclareMathOperator{\supp}{supp}

\title[Discrete homotopy and cubical homology of posets]{Discrete homotopy and cubical homology of posets with an application to subspace arrangements}

\author{So Yamagata}
\address{Department of Applied Mathematics, Fukuoka University}
\email{so.yamagata@fukuoka-u.ac.jp}

\subjclass[2020]{55Q05, 55U15, 06A07, 52C35}

\keywords{discrete homotopy theory, posets, cubical homology, discrete Hurewicz homomorphism, $k$-parabolic subspace arrangement}

\date{}

\begin{document}

\begin{abstract}
  In this paper, we extend the discrete homotopy and homology theories of Gao--Yang to arbitrary posets and establish natural isomorphisms between the resulting homotopy groups and those of Larose--Tardif and Kishimoto--Tong.
  We construct an explicit chain homotopy inverse to the cubical triangulation map.
  We also give a combinatorial formula for the discrete Hurewicz homomorphism and show that this homomorphism coincides with the classical Hurewicz homomorphism and that of Kishimoto--Tong under the corresponding isomorphisms.
  Finally, by applying these results to face posets, we obtain discrete homotopy models for complements of $k$-parabolic subspace arrangements.
\end{abstract}

\maketitle

\section{Introduction}
Discrete homotopy theory studies homotopy-theoretic invariants of discrete objects such as simplicial complexes and graphs.
One such theory, known as $A$-homotopy theory, originates in the work of Atkin~\cite{Atk74,Atk76} on connectivity
in simplicial complexes.
Later, Barcelo, Kramer, Laubenbacher, and Weaver developed a systematic theory of discrete homotopy groups~\cite{BKLW01}.
Subsequent work established connections with cubical constructions and classical homotopy theory (see~\cite{BL05,BBdLL06,CK23,CK24}).
Barcelo, Capraro, and White~\cite{BCW14} introduced a discrete cubical homology theory for metric spaces and proved a discrete analogue of the Hurewicz theorem in dimension one.
Lutz~\cite{L21} constructed natural homomorphisms from higher discrete homotopy groups to cubical homology groups of graphs.
Carranza and Kapulkin~\cite{CK24} subsequently established a discrete Hurewicz theorem for graphs.
Li, Wu, Yau, and Zhang~\cite{LWYZ24} developed a discrete homotopy theory for digraphs using grid maps.
Eldridge, Ivanov, Xu, Yau, and Zhang~\cite{EIXYZ26} proved that these homotopy groups are naturally isomorphic to the classical homotopy groups of the geometric realization of the cubical nerve of a digraph.
More recently, Kishimoto and Tong~\cite{KT26} extended discrete homotopy groups to cubical sets and established comparison and Hurewicz theorems for quasisymmetric cubical sets.
They also identified the homotopy groups of Li, Wu, Yau, and Zhang with the discrete homotopy groups of the $1$-nerve of a digraph.

Posets provide another natural setting for discrete homotopy theory.
By McCord's theorem~\cite{McC66}, the geometric realization of the order complex of a poset has the same weak homotopy type as the poset equipped with its Alexandrov topology.
Larose and Tardif~\cite{LT04} developed a discrete homotopy theory for reflexive directed graphs and showed that, when restricted to posets, its homotopy groups are naturally isomorphic to the classical homotopy groups.
Witbooi~\cite{Wi08} developed a relative version of their theory.
More recently, Gao and Yang~\cite{GY26} introduced discrete homotopy and cubical homology theories for finite posets, together with a discrete analogue of the Hurewicz homomorphism.
They also proved that the discrete homotopy groups of finite posets are isomorphic to the homotopy groups of the geometric realizations of their order complexes.

In this paper, we adapt the discrete homotopy theory of Gao and Yang to arbitrary pointed posets and establish natural isomorphisms between the resulting homotopy groups and those of Larose and Tardif and of Kishimoto and Tong.
We construct an explicit chain homotopy inverse to the cubical triangulation map for arbitrary posets.
We also give a cubical formula for the discrete Hurewicz homomorphism and identify it with the corresponding homomorphisms in classical homotopy theory and in the discrete homotopy theory of cubical sets.
These results correct the homology calculation in~\cite[Example~4.10]{GY26} and the construction of the Hurewicz homomorphism in~\cite[Section~5]{GY26}.
The relationships between these homotopy groups for a pointed poset $(P,p_0)$ are summarized in the following diagram:
\begin{equation*}
  \xymatrix@C=2.5em@R=3em{
  \pi_n^D(P,p_0)\ar[r]^{\Phi_P}_{\cong}\ar[d]_{\eta_{P,n}}^{\cong}& \pi_n^{LT}(P,p_0)\ar[r]^{\cong}& \pi_n(\lvert\Kc(P)\rvert,p_0) \\
  \pi_n^\delta(C(P),p_0)\ar[r]_{\cong}& \overline{\pi}_n(G_P,p_0).
  }
\end{equation*}
Here $\pi_n^D$ denotes our version of the Gao--Yang homotopy group, $\pi_n^{LT}$ the Larose--Tardif homotopy group, $\pi_n^\delta$ the Kishimoto--Tong homotopy group, and $\overline{\pi}_n$ the Li--Wu--Yau--Zhang homotopy group.
The cubical set $C(P)$ consists of poset maps from cubes to $P$, and $G_P$ is the loopless digraph associated with the strict order on $P$.
The isomorphisms $\Phi_P$ and $\eta_{P,n}$ are constructed in Sections~\ref{sec:disc_htpys} and~\ref{sec:discrete-hurewicz}, respectively.
The remaining isomorphisms follow from~\cite{LT04,McC66} and~\cite{KT26}.

Barcelo, Severs, and White~\cite{BSW11} conjectured that the homotopy groups of the complements of $k$-parabolic subspace arrangements agree with the discrete homotopy groups of the associated graphs.
The author gave a counterexample to this conjecture~\cite{Yam26}.
As an alternative to their graph models, we apply our results to the face posets of the Severs--White complexes~\cite{SW12}.
This gives discrete homotopy models for the complements of $k$-parabolic subspace arrangements.

The paper is organized as follows.
In Section~\ref{sec:disc_htpys}, we compare the two discrete homotopy theories.
Section~\ref{sec:cube-simplicial} establishes the chain homotopy equivalence between cubical and simplicial chain complexes of posets.
In Section~\ref{sec:discrete-hurewicz}, we construct the discrete Hurewicz homomorphism, give an explicit cubical formula, and compare our constructions with those of Kishimoto and Tong.
Finally, in Section~\ref{sec:face-poset-applications}, we apply these results to face posets of finite regular CW complexes and $k$-parabolic subspace arrangements.

\section{Discrete homotopy theories of posets and digraphs}\label{sec:disc_htpys}
In this section, we review the discrete homotopy theories of finite posets introduced by Gao and Yang~\cite{GY26} and of reflexive directed graphs introduced by Larose and Tardif~\cite{LT04}.
We then prove that their discrete homotopy groups are naturally isomorphic for arbitrary pointed posets.

\subsection{Discrete homotopy theory of posets}
We adapt the discrete homotopy theory of Gao and Yang~\cite{GY26} to arbitrary posets using maps of finite support and even-length concatenations.
\begin{defi}
  \begin{itemize}
    \item A \emph{poset} is a set $P$ equipped with a reflexive, antisymmetric, and transitive relation $\leq_P$.
          A poset is \emph{pointed} if it has a distinguished element.
    \item A \emph{poset map} $f\colon P\to Q$ is a map such that $x\leq_P y$ implies $f(x)\leq_Q f(y)$.
          For pointed posets $(P,p_0)$ and $(Q,q_0)$, a \emph{pointed poset map} $f\colon(P,p_0)\to(Q,q_0)$ is a poset map satisfying $f(p_0)=q_0$.
    \item A \emph{subposet} is a subset equipped with the induced order.
    \item The product $P\times Q$ is equipped with the coordinatewise order, i.e., $(x,y)\leq_{P\times Q}(x',y')$ if and only if $x\leq_P x'$ and $y\leq_Q y'$.
  \end{itemize}
\end{defi}

\begin{defi}
  Let $\Zb$ denote the poset whose underlying set is the set of integers and whose order relation is given by $i\leq_{\Zb}j$ if and only if $i=j$, or $i$ is even and $|i-j|=1$.
  For $n\geq 1$, we write $\Zb^n$ for the $n$-fold product of $\Zb$.
  For $p\geq 0$, let $I_p$ denote the subposet of $\Zb$ induced by $\{0,1,\ldots,p\}$.
\end{defi}

\begin{defi}
  Let $f,g\colon P\to Q$ be poset maps.
  A \emph{GY-discrete homotopy} from $f$ to $g$ is a poset map $H\colon P\times I_p\to Q$ for some integer $p\geq 0$ such that $H(x,0)=f(x)$ and $H(x,p)=g(x)$ for every $x\in P$.
\end{defi}

If $p$ is odd, a discrete homotopy $H\colon P\times I_p\to Q$ from $f$ to $g$ can be extended to a discrete homotopy $\widetilde H\colon P\times I_{p+1}\to Q$ by setting $\widetilde H(x,p+1)=g(x)$.
Thus every discrete homotopy can be replaced by one of even length with the same endpoints.

\begin{defi}
  Let $(P,p_0)$ be a pointed poset and let $Q$ be a poset.
  For a poset map $f\colon Q\to P$, define its \emph{support} by
  \begin{equation*}
    \supp(f)=\{x\in Q\mid f(x)\neq p_0\}.
  \end{equation*}
  We say that $f$ has \emph{finite support} if $\supp(f)$ is finite.
\end{defi}

\begin{defi}
  Let $(P,p_0)$ be a pointed poset and let $n\geq 1$.
  We say that two finite-support poset maps $f,g\colon\Zb^n\to P$ are \emph{GY-discretely homotopic}, written $f\simeq_{GY}g$, if there exists a discrete homotopy $H\colon\Zb^n\times I_p\to P$ from $f$ to $g$ having finite support.
\end{defi}

The relation $\simeq_{GY}$ is an equivalence relation, since discrete homotopies can be reversed and concatenated after extending their lengths to even integers.
Both operations preserve finite support.

\begin{defi}
  Let $(P,p_0)$ be a pointed poset and let $n\geq1$.
  The set of \emph{GY discrete homotopy classes} is defined by
  \begin{equation*}
    \pi_n^{GY}(P,p_0)=
    \left\{f\colon\Zb^n\to P\mid f \text{ is a finite-support poset map}\right\}\big/\simeq_{GY}.
  \end{equation*}
  The class of $f$ is denoted by $[f]$.
\end{defi}

Gao and Yang~\cite{GY26} defined a product by concatenation.
Since translations by odd integers need not preserve the order on $\Zb$, we use even-length concatenations in Subsection~\ref{subsec:GY-product}.

\subsection{Discrete homotopy theory of digraphs}
We next recall some basic definitions and notation for reflexive digraphs.

\begin{defi}
  \begin{itemize}
    \item A \emph{reflexive directed graph}, or simply a \emph{digraph}, is a pair $(X,E_X)$ consisting of a set $X$ of vertices and a set $E_X\subseteq X\times X$ of directed edges such that $(x,x)\in E_X$ for every $x\in X$.
          We write $x\to_X x'$ if $(x,x')\in E_X$.
          A digraph is \emph{pointed} if it has a distinguished vertex.
    \item A \emph{digraph homomorphism} $f\colon X\to Y$ is a function on vertices such that $x\to_X x'$ implies $f(x)\to_Y f(x')$.
    \item A digraph homomorphism $f\colon X\to Y$ between pointed digraphs $(X,x_0)$ and $(Y,y_0)$ is \emph{pointed} if $f(x_0)=y_0$.
    \item The \emph{categorical product} $X\times Y$ is a digraph with vertex set $X\times Y$, and the edge relation is given by
          \begin{equation*}
            (x,y)\to_{X\times Y}(x',y')\quad\Longleftrightarrow\quad x\to_X x' \text{ and } y\to_Y y'.
          \end{equation*}
          All products and powers of digraphs in this section are taken with respect to this product.
  \end{itemize}
\end{defi}

\begin{defi}
  Let $X$ and $Y$ be digraphs.
  We equip the set $\Hom(X,Y)$ of digraph homomorphisms from $X$ to $Y$ with the relation
  \begin{equation*}
    f\to g\quad\Longleftrightarrow\quad f(x)\to_Y g(x')\text{ whenever }x\to_X x'.
  \end{equation*}
  This makes $\Hom(X,Y)$ a digraph.
\end{defi}

Every poset $P$ determines a digraph by setting $x\to_P y$ if and only if $x\leq_P y$.
This gives a fully faithful embedding of the category of posets into the category of digraphs, preserving categorical products.
When $P$ and $Q$ are posets, the edge relation on $\Hom(P,Q)$ coincides with the pointwise order: for order-preserving maps $f,g\colon P\to Q$,
\begin{equation*}
  f\to g\quad\Longleftrightarrow\quad f(x)\leq_Q g(x)\quad\text{for all }x\in P.
\end{equation*}
Let $\Zb_{\geq0}$ denote the subposet of $\Zb$ induced by the nonnegative integers, regarded as a digraph via its order relation.

\begin{defi}
  Let $(X,x_0)$ be a pointed digraph and let $n\geq1$.
  Define $\Fc_n(X,x_0)$ to be the induced subgraph of $\Hom(\Zb_{\geq0}^n,X)$ consisting of digraph homomorphisms $u\colon\Zb_{\geq0}^n\to X$ satisfying the following conditions:
  \begin{enumerate}
    \item $u(t_1,\ldots,t_n)=x_0$ whenever $t_i=0$ for some $i$;
    \item There exists an integer $N\geq0$ such that $u(t_1,\ldots,t_n)=x_0$ whenever $t_i\geq N$ for some $i$.
  \end{enumerate}
  Its distinguished vertex is the constant map with value $x_0$.
\end{defi}

\begin{defi}
  Let $(X,x_0)$ be a pointed digraph and let $n\geq1$.
  The set of \emph{LT discrete homotopy classes} is defined by
  \begin{equation*}
    \pi_n^{LT}(X,x_0)=\pi_0\bigl(\Fc_n(X,x_0)\bigr),
  \end{equation*}
  where $\pi_0$ denotes the set of connected components of the underlying undirected graph.
  The component containing $u$ is denoted by $[u]$.
\end{defi}

Two elements $u,v\in\Fc_n(X,x_0)$ represent the same class if and only if they can be joined by a finite zigzag of directed edges.
By reflexivity, such a zigzag can be represented by a digraph homomorphism $I_p\to\Fc_n(X,x_0)$ for some $p\geq0$.
The product--Hom adjunction identifies this with a digraph homomorphism $H\colon\Zb_{\geq0}^n\times I_p\longrightarrow X$ such that $H(-,0)=u$, $H(-,p)=v$, and $H(-,t)\in\Fc_n(X,x_0)$ for every $t\in I_p$.

The integer $N$ in the definition of $\Fc_n(X,x_0)$ may always be chosen to be even.
It is shown in \cite{LT04} that $\pi_n^{LT}$ is a covariant functor from pointed digraphs to groups.

\subsection{Comparison of the two discrete homotopy theories}\label{subsec:GY-product}
We now compare $\pi_n^{GY}(P,p_0)$ with
$\pi_n^{LT}(P,p_0)$.
The comparison relies on the following invariance under even translations.

\begin{lem}\label{lem:even-padding-GY}
  Let $(P,p_0)$ be a pointed poset, let $n\geq1$, and let $f\colon\Zb^n\to P$ be a poset map with finite support.
  For $1\leq i\leq n$ and $k\in\Zb$, define $\tau_{i,2k}f\colon\Zb^n\to P$ by
  \begin{equation*}
    (\tau_{i,2k}f)(x_1,\ldots,x_n)=f(x_1,\ldots,x_i-2k,\ldots,x_n).
  \end{equation*}
  Then $[\tau_{i,2k}f]=[f]$ in $\pi_n^{GY}(P,p_0)$.
\end{lem}

\begin{proof}
  Following~\cite{LT04}, for each integer $a$, define $m_a\colon\Zb\to\Zb$ by
  \begin{equation*}
    m_a(t)=
    \begin{cases}
      t,   & t\leq a,   \\
      a,   & t=a+1,     \\
      t-2, & t\geq a+2.
    \end{cases}
  \end{equation*}
  Each $m_a$ is order-preserving.
  Moreover, $m_a$ and $m_{a+1}$ differ only at $t=a+1,a+2$, where $m_a(t)=a$ and $m_{a+1}(t)=a+1$.
  Hence, with respect to the pointwise order, $m_a\leq m_{a+1}$ if $a$ is even and $m_{a+1}\leq m_a$ if $a$ is odd.
  Fix $1\leq i\leq n$, and define $f_a\colon\Zb^n\to P$ by $f_a(x_1,\ldots,x_n)=f(x_1,\ldots,m_a(x_i),\ldots,x_n)$.
  Each $f_a$ is order-preserving, and $f_a\leq f_{a+1}$ if $a$ is even and $f_{a+1}\leq f_a$ if $a$ is odd.

  Choose an integer $r\geq0$ such that $\supp(f)\subseteq\{-r,\ldots,r\}^n$.
  Let $A$ and $B$ be even integers satisfying $A<-r$ and $B>r$.
  Then $f_A=\tau_{i,2}f, f_B=f$.
  Since $A$ is even, the pointwise comparisons above show that the map
  \begin{equation*}
    H\colon\Zb^n\times I_{B-A}\to P,\qquad H(x,t)=f_{A+t}(x),
  \end{equation*}
  is order-preserving.
  Since $m_a$ has finite fibers, each $f_a$ has finite support.
  As $I_{B-A}$ is finite, $H$ also has finite support.

  Consequently, $[\tau_{i,2}f]=[f]\quad\text{in }\pi_n^{GY}(P,p_0)$.
  Iteration gives the assertion for $k\geq0$.
  For $k<0$, applying the positive case to $\tau_{i,2k}f$ gives $[f]=[\tau_{i,-2k}\tau_{i,2k}f]=[\tau_{i,2k}f]$.
\end{proof}

\begin{lem}\label{lem:even-padding-LT}
  Let $(P,p_0)$ be a pointed poset, let $n\geq1$, and let $u\in\Fc_n(P,p_0)$.
  For $1\leq i\leq n$ and an integer $k\geq0$, define $s_{i,2k}u\colon\Zb_{\geq0}^n\to P$ by
  \begin{equation*}
    (s_{i,2k}u)(t_1,\ldots,t_n)=
    \begin{cases}
      p_0,                             & 0\leq t_i<2k, \\
      u(t_1,\ldots,t_i-2k,\ldots,t_n), & t_i\geq2k.
    \end{cases}
  \end{equation*}
  Then $[s_{i,2k}u]=[u]$ in $\pi_n^{LT}(P,p_0)$.
\end{lem}
\begin{proof}
  Let $u\in\Fc_n(P,p_0)$.
  Choose an even integer $N$ such that $u(t_1,\ldots,t_n)=p_0$ whenever $t_i\geq N$ for some $i$.
  For each integer $a$ with $0\leq a\leq N$, let $m_a|_{\Zb_{\geq0}}\colon \Zb_{\geq0}\to \Zb_{\geq0}$ be the restriction of the map defined in the proof of Lemma~\ref{lem:even-padding-GY}, and set $u_a(t_1,\ldots,t_n)=u(t_1,\ldots,m_a(t_i),\ldots,t_n)$.
  Each $u_a$ belongs to $\Fc_n(P,p_0)$.

  Since $u_a\leq u_{a+1}$ if $a$ is even and $u_{a+1}\leq u_a$ if $a$ is odd, the map $H\colon\Zb_{\geq0}^n\times I_N\to P, H(t,a)=u_a(t)$ is order-preserving.
  Moreover, $H(-,a)\in\Fc_n(P,p_0)$ for every $a\in I_N$.
  Since $u_0=s_{i,2}u$ and $u_N=u$, we obtain $[s_{i,2}u]=[u]$ in $\pi_n^{LT}(P,p_0)$.
  Iterating this identity gives $[s_{i,2k}u]=[u]$ for $k\geq0$.
\end{proof}
For finite-support poset maps $f,g\colon\Zb^n\to P$, choose a sufficiently large even integer $R$ such that $\supp(f)\cup\supp(g)\subseteq\{-R+1,\ldots,R-1\}^n$.
Define the binary operation $\star_R$ by
\begin{equation*}
  (f\star_R g)(x_1,\ldots,x_n)=
  \begin{cases}
    f(x_1,\ldots,x_n),        & x_1\leq R, \\
    g(x_1-2R,x_2,\ldots,x_n), & x_1>R.
  \end{cases}
\end{equation*}
This map has finite support, and it is order-preserving on each side of the gluing interface, since translation by $2R$ preserves the order on $\Zb$.
Across the interface, the only possible comparison in the first coordinate is $R\leq R+1$.
Since $g(-R,y_2,\ldots,y_n)=p_0$, we have $f(R,x_2,\ldots,x_n)=p_0\leq g(1-R,y_2,\ldots,y_n)$, which proves order preservation across the interface.

We now prove the main result of this section.
\begin{thm}\label{thm:GY-LT-comparison}
  Let $(P,p_0)$ be a pointed poset and let $n\geq1$.
  The operation $\star_R$ induces a well-defined group structure on $\pi_n^{GY}(P,p_0)$, and there is a natural group isomorphism
  \begin{equation*}
    \Phi_P\colon\pi_n^{GY}(P,p_0)\longrightarrow\pi_n^{LT}(P,p_0).
  \end{equation*}
\end{thm}
\begin{proof}
  Let $f\colon\Zb^n\to P$ be a poset map with finite support.
  Choose an even integer $R\geq0$ such that $\supp(f)\subseteq\{-R+1,\ldots,R-1\}^n$.
  Define $T_Rf\colon \Zb_{\geq0}^n\to P$ by
  \begin{equation*}
    (T_Rf)(t_1,\ldots,t_n)=f(t_1-R,\ldots,t_n-R).
  \end{equation*}
  Since $R$ is even, translation by $R$ preserves the order on $\Zb$, and hence $T_Rf$ is a poset map.
  By the choice of $R$, we have $(T_Rf)(t_1,\ldots,t_n)=p_0$ whenever $t_i=0$ or $t_i\geq2R$ for some $i$.
  Thus $T_Rf\in\Fc_n(P,p_0)$.
  Let $R'\geq R$ be another sufficiently large even integer.
  Then $T_{R'}f=s_{1,R'-R}\cdots s_{n,R'-R}(T_Rf)$.
  Hence $[T_{R'}f]=[T_Rf]$ in $\pi_n^{LT}(P,p_0)$ by Lemma~\ref{lem:even-padding-LT}.

  Suppose that $f\simeq_{GY}g$ via $H\colon\Zb^n\times I_p\to P$.
  Choose an even integer $R$ such that $\supp(H)\subseteq\{-R+1,\ldots,R-1\}^n\times I_p$.
  Define $\widetilde H\colon\Zb_{\geq0}^n\times I_p\to P$ by $\widetilde H(t,s)=H(t_1-R,\ldots,t_n-R,s)$.
  Then $\widetilde H$ is order-preserving, $\widetilde H(-,s)\in\Fc_n(P,p_0)$ for every $s\in I_p$, and $\widetilde H(-,0)=T_Rf$, $\widetilde H(-,p)=T_Rg$.
  Hence $[T_Rf]=[T_Rg]$ in $\pi_n^{LT}(P,p_0)$, so the map $\Phi_P([f])=[T_Rf]$ is well-defined.

  Conversely, let $u\in\Fc_n(P,p_0)$.
  Define $\widehat{u}\colon\Zb^n\to P$ by
  \begin{equation*}
    \widehat{u}(x_1,\ldots,x_n)=
    \begin{cases}
      u(x_1,\ldots,x_n), & x_i\geq0 \text{ for every }i, \\
      p_0,               & x_i<0 \text{ for some }i.
    \end{cases}
  \end{equation*}
  Since $u$ is order-preserving and takes the value $p_0$ whenever some coordinate is zero, the extension $\widehat{u}$ is order-preserving.
  Choose $N\geq0$ such that $u(t)=p_0$ whenever $t_i\geq N$ for some $i$.
  Then $\supp(\widehat{u})\subseteq\{1,\ldots,N-1\}^n$.
  Hence $\widehat{u}$ has finite support.

  Suppose that $[u]=[v]$ in $\pi_n^{LT}(P,p_0)$.
  Then there exists a poset map $H\colon\Zb_{\geq0}^n\times I_p\to P$ such that $H(-,0)=u$, $H(-,p)=v$, and $H(-,t)\in\Fc_n(P,p_0)$ for every $t\in I_p$.
  Define $\widehat{H}\colon\Zb^n\times I_p\to P$ by
  \begin{equation*}
    \widehat{H}(x,t)=
    \begin{cases}
      H(x,t), & x_i\geq0 \text{ for every }i, \\
      p_0,    & x_i<0 \text{ for some }i.
    \end{cases}
  \end{equation*}
  Since $H$ is order-preserving and $H(x,t)=p_0$ whenever some coordinate of $x$ is zero, the extension $\widehat{H}$ is order-preserving.
  Moreover, since $I_p$ is finite and each $H(-,t)$ belongs to $\Fc_n(P,p_0)$, the map $\widehat{H}$ has finite support.
  Since $\widehat{H}(-,0)=\widehat{u}$ and $\widehat{H}(-,p)=\widehat{v}$, we obtain $\widehat{u}\simeq_{GY}\widehat{v}$.
  Thus the assignment $\Xi_P([u])=[\widehat{u}]$ defines a well-defined map $\Xi_P\colon\pi_n^{LT}(P,p_0)\longrightarrow\pi_n^{GY}(P,p_0)$.

  Let $f\colon\Zb^n\to P$ have finite support, and choose an even integer $R$ such that
  $\supp(f)\subseteq\{-R+1,\ldots,R-1\}^n$.
  Then $\widehat{T_Rf}=\tau_{1,R}\tau_{2,R}\cdots\tau_{n,R}f$.
  By Lemma~\ref{lem:even-padding-GY}, $\Xi_P\Phi_P([f])=[f]$.
  On the other hand, let $u\in\Fc_n(P,p_0)$, and choose a sufficiently large even integer $R$.
  Then $T_R\widehat{u}=s_{1,R}s_{2,R}\cdots s_{n,R}u$.
  Again, Lemma~\ref{lem:even-padding-LT} gives $\Phi_P\Xi_P([u])=[u]$.
  Thus $\Phi_P$ and $\Xi_P$ are mutually inverse.

  We now show that $\Phi_P$ preserves the product.
  Let $f,g\colon\Zb^n\to P$ be finite-support poset maps, and choose an even integer $R$ such that $\supp(f)\cup\supp(g)\subseteq\{-R+1,\ldots,R-1\}^n$.
  Put $a=T_Rf$ and $b=T_Rg$.
  Then $a,b\in\Fc_n(P,p_0)$, and $[a]=\Phi_P([f])$ and $[b]=\Phi_P([g])$.
  By~\cite[Definition~2.6]{LT04}, the concatenation of $a$ and $b$ is represented by
  \begin{equation*}
    (a,b)_{2R}(t)=
    \begin{cases}
      a(t),                     & t_1\leq 2R, \\
      b(t_1-2R,t_2,\ldots,t_n), & t_1>2R.
    \end{cases}
  \end{equation*}
  Then, by definition we have $T_R(f\star_R g)=(a,b)_{2R}$.
  Although $R$ need not satisfy the original support bound for $f\star_R g$, the map $T_R(f\star_R g)$ belongs to
  $\Fc_n(P,p_0)$.
  For any sufficiently large even integer $S>3R$, we have $T_S(f\star_R g)=s_{1,S-R}\cdots s_{n,S-R}\bigl(T_R(f\star_R g)\bigr)$.
  Hence Lemma~\ref{lem:even-padding-LT} gives $\Phi_P([f\star_R g])=[T_R(f\star_R g)]=[(a,b)_{2R}]=\Phi_P([f])\cdot\Phi_P([g])$.
  Since $\Phi_P$ is bijective, the identity above shows that $[f\star_R g]$ is independent of the choice of $R$ and of the representatives.
  Thus $\star_R$ induces a group structure on $\pi_n^{GY}(P,p_0)$ for which $\Phi_P$ is an isomorphism.
  Finally, the identity $T_R(\varphi\circ f)=\varphi\circ T_Rf$ for every pointed poset map $\varphi\colon(P,p_0)\to(Q,q_0)$ shows that $\Phi_P$ is natural.
\end{proof}

We henceforth denote $\pi_n^{GY}(P,p_0)$, equipped with the product induced by $\star_R$, by $\pi_n^D(P,p_0)$ and call it the \emph{$n$-th discrete homotopy group} of the pointed poset $(P,p_0)$.
By Theorem~\ref{thm:GY-LT-comparison}, $\pi_n^D$ defines a covariant functor from pointed posets to groups.

Let $\Kc(P)$ denote the order complex of $P$.
Let $P_{\mathrm{Alex}}$ denote $P$ equipped with the Alexandrov topology whose open sets are the order ideals.
Define $\mu_P\colon\lvert\Kc(P)\rvert\longrightarrow P_{\mathrm{Alex}}$ by $\mu_P(u)=x_0$ whenever $u$ lies in the interior of a simplex $[x_0,\ldots,x_q]$ with $x_0<\cdots<x_q$.
The map $\mu_P$ is a natural weak homotopy equivalence by McCord's theorem~\cite{McC66} (see also~\cite[Remark~1.4.16]{Bar11}).
Let $\Delta_{P,n}\colon\pi_n^{LT}(P,p_0)\xrightarrow{\cong}\pi_n(P_{\mathrm{Alex}},p_0)$ be the natural isomorphism constructed in~\cite[Section~4 and Theorem~4.11]{LT04}.
Combining this with Theorem~\ref{thm:GY-LT-comparison}, we obtain the following corollary.

\begin{cor}\label{cor:discrete-classical-homotopy}
  Let $(P,p_0)$ be a pointed poset and let $n\geq1$.
  There is a natural group isomorphism $\rho_{P,n}=(\mu_P)_*^{-1}\circ\Delta_{P,n}\circ\Phi_P\colon\pi_n^D(P,p_0)\xrightarrow{\cong}\pi_n(\lvert\Kc(P)\rvert,p_0)$.
  In particular, $\pi_n^D(P,p_0)$ is abelian for $n\geq2$.
\end{cor}

\section{Comparison of cubical and simplicial homology groups}\label{sec:cube-simplicial}
In this section, we recall the cubical chain complex and the triangulation map for posets introduced in~\cite{GY26}.
The comparison between the cubical and simplicial nerves of a category was studied by Golasi\'nski~\cite{Gol81} and Antolini~\cite{Ant02}.
In particular, Antolini proved that the cubical and simplicial classifying spaces of a category are homotopy equivalent.
Muranov and Jimenez~\cite{MJ23} established a chain homotopy equivalence between the singular cubical and path chain complexes of transitive digraphs without directed cycles, which gives the corresponding chain homotopy equivalence for finite posets.
Here we give a direct proof for arbitrary posets by constructing a different explicit chain homotopy inverse to the triangulation map.
We also correct the computation in~\cite[Example~4.10]{GY26}.
Unless otherwise specified, all chain complexes and homology groups in this section are taken with integer coefficients.

\subsection{Cubical chains and the triangulation map}
Let $Q_1=\{0<1\}$, and let $Q_n=Q_1^n$ be equipped with the product order for $n\geq1$.
Set $Q_0=\{*\}$.

For $1\leq i\leq n$ and $\epsilon\in\{0,1\}$, define $\delta_i^\epsilon\colon Q_{n-1}\to Q_n$ by
\begin{equation*}
  \delta_i^\epsilon(a_1,\ldots,a_{n-1})=(a_1,\ldots,a_{i-1},\epsilon,a_i,\ldots,a_{n-1}).
\end{equation*}
Let $\pi_i\colon Q_n\to Q_{n-1}$ be the projection deleting the $i$-th coordinate.

\begin{defi}
  Let $P$ be a poset.
  For $n\geq0$, let $C(P)_n$ be the set of order-preserving maps from $Q_n$ to $P$.
  An element $\sigma\in C(P)_n$ is called an \emph{$n$-cube} in $P$.
  Define the face and degeneracy maps by $f_i^\epsilon\sigma=\sigma\circ\delta_i^\epsilon$, $s_i\tau=\tau\circ\pi_i$, where $\sigma\in C(P)_n$ and $\tau\in C(P)_{n-1}$.
  These operators satisfy the standard cubical identities (see, e.g.,~\cite{GrMa03,CK23}), making $C(P)$ a cubical set.
  An $n$-cube $\sigma$ is called \emph{degenerate} if $f_i^0\sigma=f_i^1\sigma$ for some $1\leq i\leq n$.
\end{defi}
\begin{rem}
  The cubical set $C(P)$ naturally admits connections induced by the minimum and maximum operations on adjacent coordinates (see~\cite{GrMa03,CK24}).
  Coordinate permutations of $Q_n$ induce symmetries on $C(P)_n$ by precomposition.
  Thus $C(P)$ is a symmetric cubical set and, in particular, a quasisymmetric cubical set in the sense of~\cite{KT26}.
  In this section, we use only the face and degeneracy maps.
\end{rem}

Let $L_n^\square(P)$ be the free abelian group generated by the $n$-cubes in $P$, and let $D_n^\square(P)\subseteq L_n^\square(P)$ be the subgroup generated by the degenerate $n$-cubes.
Define $C_n^\square(P)=L_n^\square(P)/D_n^\square(P)$.
For $n\geq1$, define $\partial_n^\square\colon L_n^\square(P)\to L_{n-1}^\square(P)$ on generators by
\begin{equation*}
  \partial_n^\square\sigma=\sum_{i=1}^n(-1)^i\bigl(f_i^0\sigma-f_i^1\sigma\bigr).
\end{equation*}
We set $C_{-1}^\square(P)=0$ and $\partial_0^\square=0$.
The cubical identities imply that $\partial_n^\square(D_n^\square(P))\subseteq D_{n-1}^\square(P)$ and $\partial_{n-1}^\square\partial_n^\square=0$.
Thus the boundary operators define a chain complex $C_*^\square(P)=\bigl(C_n^\square(P),\partial_n^\square\bigr)_{n\geq0}$.
We write $H_n^\square(P)=H_n(C_*^\square(P))$ for the $n$-th cubical homology group of $P$ and call it the \emph{$n$-th discrete cubical homology group} of $P$.
Note that a poset map $u\colon P\to P'$ induces a chain map $u_\#^\square\colon C_*^\square(P)\longrightarrow C_*^\square(P')$ by $u_\#^\square(\sigma)=u\circ\sigma$.
Hence cubical homology defines a covariant functor from posets to graded abelian groups.
Equivalently, $C_*^\square(P)$ is the normalized cubical chain complex of the cubical set $C(P)$.

Let $\Kc(P)$ denote the order complex of a poset $P$.
Its $n$-simplices are the chains $x_0<\cdots<x_n$ in $P$.
Let $C_n^\Delta(\Kc(P))$ be the free abelian group generated by the oriented simplices $[x_0,\ldots,x_n]$, with boundary operator, for $n\geq1$,
\begin{equation*}
  \partial_n^\Delta[x_0,\ldots,x_n]=\sum_{j=0}^n(-1)^j[x_0,\ldots,\widehat{x_j},\ldots,x_n].
\end{equation*}
We set $C_{-1}^\Delta(\Kc(P))=0$ and $\partial_0^\Delta=0$.
We set $[x_0,\ldots,x_n]=0$ whenever $x_0\leq\cdots\leq x_n$ is not strictly increasing.
Let $e_1,\ldots,e_n$ be the standard basis vectors of $\Rb^n$.
For $\pi\in S_n$, set $v_0^\pi=0$, $v_k^\pi=e_{\pi(1)}+\cdots+e_{\pi(k)}$ for $1\leq k\leq n$.
The chains $v_0^\pi<\cdots<v_n^\pi$, indexed by $\pi\in S_n$, form the standard triangulation of $Q_n$.

Define $\Theta_{P,n}\colon C_n^\square(P)\to C_n^\Delta(\Kc(P))$ by
\begin{equation*}
  \Theta_{P,n}(\sigma)=\sum_{\pi\in S_n}\sgn(\pi)[\sigma(v_0^\pi),\ldots,\sigma(v_n^\pi)]
\end{equation*}
for an $n$-cube $\sigma\colon Q_n\to P$.
For $n=0$, set $\Theta_{P,0}(\sigma)=[\sigma(*)]$.
As in~\cite[Proposition~4.4]{GY26}, the maps $\Theta_{P,n}$ induce a chain map $\Theta_P\colon C_*^\square(P)\longrightarrow C_*^\Delta(\Kc(P))$.
The construction applies to arbitrary posets and is natural in $P$.

\subsection{Chain homotopy equivalence}
We construct a chain map $\Psi_P\colon C_*^\Delta(\Kc(P))\to C_*^\square(P)$ and show that it is a chain-homotopy inverse to $\Theta_P$.

Let $\alpha=[x_0,\ldots,x_n]$ be an $n$-simplex of $\Kc(P)$, regarded as an order-preserving map $\alpha\colon[n]\to P$, where $[n]=\{0<1<\cdots<n\}$.
For each $n\geq1$, define $\lambda_n\colon Q_n\to[n]$ by
\begin{equation*}
  \lambda_n(a)=\max\bigl(\{0\}\cup\{j\in\{1,\ldots,n\}\mid a_1=\cdots=a_j=1\}\bigr),
\end{equation*}
where $a=(a_1,\ldots,a_n)$.
For $n=0$, set $\lambda_0(*)=0$.
Since $\lambda_n$ is order-preserving, the composition $\gamma_\alpha=\alpha\circ\lambda_n\colon Q_n\to P$ is an $n$-cube in $P$.

Define $\Psi_{P,n}\colon C_n^\Delta(\Kc(P))\longrightarrow C_n^\square(P)$ by $\Psi_{P,n}(\alpha)=\gamma_\alpha$, extended linearly.
For $n=0$, set $\Psi_{P,0}([x])=\sigma_x$, where $\sigma_x(*)=x$.
The following lemma holds.

\begin{lem}\label{lem:simplicial-to-cubical}
  The homomorphisms $\Psi_{P,n}$ define a chain map $\Psi_P\colon C_*^\Delta(\Kc(P))\longrightarrow C_*^\square(P)$.
  Moreover, $\Theta_P\Psi_P=\id_{C_*^\Delta(\Kc(P))}$.
\end{lem}

\begin{proof}
  Let $\alpha=[x_0,\ldots,x_n]$ with $n\geq1$.
  We first show that $\partial_n^\square\Psi_{P,n}(\alpha)=\Psi_{P,n-1}\partial_n^\Delta(\alpha)$.
  For $a\in Q_{n-1}$, put $k=\lambda_{n-1}(a)$.
  Then, we have
  \begin{equation*}
    \lambda_n(\delta_i^0(a))=\min(k,i-1),\qquad\lambda_n(\delta_i^1(a))=
    \begin{cases}
      k,   & k<i-1,     \\
      k+1, & k\geq i-1.
    \end{cases}
  \end{equation*}
  It follows that $f_i^0\gamma_\alpha$ is degenerate for $1\leq i<n$, and $f_n^0\gamma_\alpha=\gamma_{[x_0,\ldots,x_{n-1}]}$, $f_i^1\gamma_\alpha=\gamma_{[x_0,\ldots,\widehat{x_{i-1}},\ldots,x_n]}$ for $1\leq i\leq n$.
  Consequently,
  \begin{align*}
    \partial_n^\square\Psi_{P,n}(\alpha) & =\sum_{i=1}^n(-1)^i(f_i^0\gamma_\alpha-f_i^1\gamma_\alpha)                                                    \\
                                         & =(-1)^n\gamma_{[x_0,\ldots,x_{n-1}]}+\sum_{i=1}^n(-1)^{i+1}\gamma_{[x_0,\ldots,\widehat{x_{i-1}},\ldots,x_n]} \\
                                         & =\sum_{j=0}^n(-1)^j\gamma_{[x_0,\ldots,\widehat{x_j},\ldots,x_n]}=\Psi_{P,n-1}\partial_n^\Delta(\alpha).
  \end{align*}
  Thus $\Psi_P$ is a chain map.

  To compute $\Theta_P\Psi_P(\alpha)$, we have
  \begin{align*}
    \Theta_{P,n}\Psi_{P,n}(\alpha)=\Theta_{P,n}(\gamma_\alpha) & =\sum_{\pi\in S_n}\sgn(\pi)[\gamma_\alpha(v_0^\pi),\ldots,\gamma_\alpha(v_n^\pi)]  \\
                                                               & =\sum_{\pi\in S_n}\sgn(\pi)[x_{\lambda_n(v_0^\pi)},\ldots,x_{\lambda_n(v_n^\pi)}].
  \end{align*}
  For $\pi=\id$, we have $v_k^\pi=e_1+\cdots+e_k$, so $\lambda_n(v_k^\pi)=k$ for every $0\leq k\leq n$.
  Hence the corresponding summand is $\alpha$.
  Suppose that $\pi\neq\id$.
  Then there exists $k$ such that $\pi(k)$ is not the smallest element of $\{1,\ldots,n\}\setminus\{\pi(1),\ldots,\pi(k-1)\}$.
  Let $j=\min\bigl(\{1,\ldots,n\}\setminus\{\pi(1),\ldots,\pi(k-1)\}\bigr)$.
  Since $\pi(k)>j$, the first $j-1$ coordinates of both $v_{k-1}^\pi$ and $v_k^\pi$ are $1$, while their $j$-th coordinates are $0$.
  Hence $\lambda_n(v_{k-1}^\pi)=j-1=\lambda_n(v_k^\pi)$.
  Thus the corresponding simplex has two consecutive equal vertices and is zero in $C_n^\Delta(\Kc(P))$.
  Therefore, only the term for $\pi=\id$ remains, giving $\Theta_{P,n}\Psi_{P,n}(\alpha)=\alpha$.
  The degree-zero case follows directly from the definitions.
\end{proof}

\begin{lem}\label{lem:cubical-contraction}
  Let $P$ be a poset with a least element $p_0$.
  Then the augmented cubical chain complex
  \begin{equation*}
    \cdots \longrightarrow C_1^\square(P)\xrightarrow{\partial_1^\square}C_0^\square(P)\xrightarrow{\epsilon} \Zb\longrightarrow 0,
  \end{equation*}
  where $\epsilon([x])=1$ for every $x\in P$, is contractible.
\end{lem}
\begin{proof}
  For an $n$-cube $\sigma\colon Q_n\to P$, define $c\sigma\colon Q_{n+1}\to P$ by
  \begin{equation*}
    (c\sigma)(a,t)=
    \begin{cases}
      p_0,       & t=0, \\
      \sigma(a), & t=1.
    \end{cases}
  \end{equation*}
  Since $p_0\leq\sigma(a)$ for every $a\in Q_n$, the map $c\sigma$ is order-preserving.
  Moreover, if $\sigma$ is degenerate in some coordinate, then so is $c\sigma$.
  Thus $c$ induces homomorphisms on the normalized cubical chain groups.

  For $1\leq i\leq n$, we have $f_i^\epsilon(c\sigma)=c(f_i^\epsilon\sigma)$, since these face operators do not affect the last coordinate.
  On the other hand, $f_{n+1}^0(c\sigma)=p_0^{(n)}$ and $f_{n+1}^1(c\sigma)=\sigma$, where $p_0^{(n)}$ denotes the constant $n$-cube at $p_0$.
  Since $p_0^{(n)}$ is degenerate for $n\geq1$,
  we obtain
  \begin{align*}
    \partial_{n+1}^\square(c\sigma) & =\sum_{i=1}^{n}(-1)^i\bigl(c(f_i^0\sigma)-c(f_i^1\sigma)\bigr)+(-1)^{n+1}(p_0^{(n)}-\sigma)=c(\partial_n^\square\sigma)+(-1)^n\sigma
  \end{align*}
  for $n\geq1$.
  Define $h_n(\sigma)=(-1)^n c\sigma$ for $n\geq0$.
  Then, for $n\geq1$,
  \begin{align*}
    (\partial_{n+1}^\square h_n+h_{n-1}\partial_n^\square)(\sigma)=(-1)^n\partial_{n+1}^\square(c\sigma)+(-1)^{n-1}c(\partial_n^\square\sigma)=\sigma.
  \end{align*}

  In degree zero, let $\epsilon\colon C_0^\square(P)\to\Zb$ be the augmentation, and define $\eta\colon\Zb\to C_0^\square(P)$ by $\eta(1)=[p_0]$.
  For a $0$-cube $\sigma$ with $\sigma(*)=x$, we have $\partial_1^\square h_0(\sigma)=[x]-[p_0]=(\id-\eta\epsilon)(\sigma)$.
  Hence $\partial_1^\square h_0=\id-\eta\epsilon$.
  Taking $h_{-1}=\eta$, we obtain $\partial_1^\square h_0+h_{-1}\epsilon=\id$ and $\epsilon h_{-1}=\id_{\Zb}$.
  Thus $h_*$ contracts the augmented cubical chain complex.
\end{proof}

We retain normalization by ordinary degeneracies only, whereas the chain complex considered in~\cite[Section~4]{Ant02} also quotients by
connections.
By~\cite[Corollary~3.10]{BGJW21a}, the subcomplex generated by connections is acyclic, so quotienting by connections does not change
the homology.

\begin{thm}
  For every poset $P$, the triangulation map
  \begin{equation*}
    \Theta_P\colon C_*^\square(P)\longrightarrow C_*^\Delta(\Kc(P))
  \end{equation*}
  is a chain homotopy equivalence with chain-homotopy inverse $\Psi_P$. The maps $\Theta_P$ are natural in $P$.
\end{thm}
\begin{proof}
  By Lemma~\ref{lem:simplicial-to-cubical}, we have $\Theta_P\Psi_P=\id_{C_*^\Delta(\Kc(P))}$.
  It remains to construct a chain homotopy between $\Psi_P\Theta_P$ and $\id_{C_*^\square(P)}$.
  For an $n$-cube $\sigma\colon Q_n\to P$,
  consider the induced subposet $\sigma(Q_n)$ of $P$.
  Since $\sigma(0,\ldots,0)$ is the least element
  of $\sigma(Q_n)$, Lemma~\ref{lem:cubical-contraction} gives $H_k^\square(\sigma(Q_n))=0$ for $k\geq1$.
  Moreover, if $\tau$ is a face of $\sigma$, then $\tau(Q_{n-1})\subseteq\sigma(Q_n)$.
  Thus $C_*^\square(\tau(Q_{n-1}))\subseteq C_*^\square(\sigma(Q_n))\subseteq C_*^\square(P)$.

  We construct homomorphisms $h_n\colon C_n^\square(P)\longrightarrow C_{n+1}^\square(P)$ for $n\geq0$ such that
  \begin{equation*}
    \Psi_{P,n}\Theta_{P,n}-\id_{C_n^\square(P)}=\partial_{n+1}^\square h_n+h_{n-1}\partial_n^\square.
  \end{equation*}
  We also require that, for every nondegenerate $n$-cube $\sigma$, $h_n(\sigma)\in C_{n+1}^\square(\sigma(Q_n))$.

  Set $h_{-1}=0$.
  Since $\Psi_{P,0}\Theta_{P,0}=\id_{C_0^\square(P)}$, we may take $h_0=0$.
  Let $n\geq1$, and suppose that $h_j$ has been constructed for $0\leq j<n$, satisfying
  \begin{equation*}
    \Psi_{P,j}\Theta_{P,j}-\id_{C_j^\square(P)}=\partial_{j+1}^\square h_j+h_{j-1}\partial_j^\square,
  \end{equation*}
  with $h_j(\tau)\in C_{j+1}^\square(\tau(Q_j))$ for every nondegenerate $j$-cube $\tau$.
  For a nondegenerate $n$-cube $\sigma\colon Q_n\to P$, define $z_\sigma=\Psi_{P,n}\Theta_{P,n}(\sigma)-\sigma-h_{n-1}(\partial_n^\square\sigma)$.
  Since $\Psi_P\Theta_P$ is a chain map, the induction hypothesis gives
  \begin{align*}
    \partial_n^\square z_\sigma & =\bigl(\Psi_{P,n-1}\Theta_{P,n-1}-\id_{C_{n-1}^\square(P)}\bigr)(\partial_n^\square\sigma)-\partial_n^\square h_{n-1}
    (\partial_n^\square\sigma)                                                                                                                          \\
                                & =h_{n-2}\partial_{n-1}^\square\partial_n^\square\sigma                                                                \\
                                & =0.
  \end{align*}
  Hence $z_\sigma$ is an $n$-cycle.
  Moreover, $\Psi_{P,n}\Theta_{P,n}(\sigma)$ and $\sigma$ belong to $C_n^\square(\sigma(Q_n))$.
  Every nondegenerate face $\tau$ of $\sigma$
  satisfies $\tau(Q_{n-1})\subseteq\sigma(Q_n)$, so the induction hypothesis also gives $h_{n-1}(\partial_n^\square\sigma)\in C_n^\square(\sigma(Q_n))$.
  Consequently, $z_\sigma\in C_n^\square(\sigma(Q_n))$.
  Since $n\geq1$ and $H_n^\square(\sigma(Q_n))=0$, there exists $w_\sigma\in C_{n+1}^\square(\sigma(Q_n))$ such that $\partial_{n+1}^\square w_\sigma=z_\sigma$.
  Define $h_n(\sigma)=w_\sigma$ and extend linearly over the nondegenerate $n$-cubes.
  By the definition of $z_\sigma$, we obtain
  \begin{equation*}
    \Psi_{P,n}\Theta_{P,n}-\id_{C_n^\square(P)}=\partial_{n+1}^\square h_n+h_{n-1}\partial_n^\square.
  \end{equation*}
  This completes the induction.
  Therefore, we have $\Psi_P\Theta_P\simeq\id_{C_*^\square(P)}$.
  The naturality of $\Theta_P$ follows directly from its definition.
\end{proof}

Let $A$ be an abelian group.
Define $C_*^\square(P;A)=C_*^\square(P)\otimes_{\Zb}A, H_n^\square(P;A)=H_n(C_*^\square(P;A))$.
Similarly, let $C_*^\Delta(\Kc(P);A)=C_*^\Delta(\Kc(P))\otimes_{\Zb}A,H_n^\Delta(\Kc(P);A)=H_n(C_*^\Delta(\Kc(P);A))$.

\begin{cor}\label{cor:cubical-simplicial-homology}
  Let $P$ be a poset, $A$ an abelian group, and $n\geq0$.
  The triangulation map induces a natural isomorphism
  \begin{equation*}
    (\Theta_P\otimes\id_A)_*\colon H_n^\square(P;A)\xrightarrow{\cong}H_n^\Delta(\Kc(P);A).
  \end{equation*}
  Consequently,
  \begin{equation*}
    H_n^\square(P;A)\cong H_n(\lvert\Kc(P)\rvert;A).
  \end{equation*}
\end{cor}

\begin{rem}\label{rem:GY-example-correction}
  Example~4.10 of~\cite{GY26} claims that cubical and simplicial homology need not agree.
  We give an explicit correction to the calculation in that example.

  Let $X=\{a,b,c,d,e,f\}$ be the poset whose Hasse diagram is shown in Figure~\ref{fig:GY-example-poset}.
  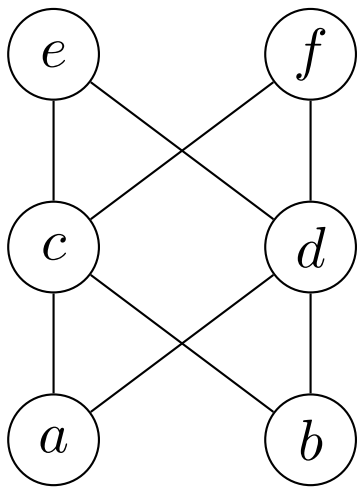
\begin{figure}[htbp]
    \centering
    \begin{tikzpicture}[
        scale=0.85,
        every node/.style={
            circle,
            draw,
            inner sep=1.5pt,
            minimum size=6mm
          }
      ]
      \node (a) at (0,0) {$a$};
      \node (b) at (2,0) {$b$};
      \node (c) at (0,1.5) {$c$};
      \node (d) at (2,1.5) {$d$};
      \node (e) at (0,3) {$e$};
      \node (f) at (2,3) {$f$};

      \foreach \x in {a,b}
      \foreach \y in {c,d}
      \draw (\x) -- (\y);

      \foreach \x in {c,d}
      \foreach \y in {e,f}
      \draw (\x) -- (\y);
    \end{tikzpicture}
    \caption{The Hasse diagram of the poset $X$
      in~\cite[Example~4.10]{GY26}.}
    \label{fig:GY-example-poset}
  \end{figure}
  Write a $2$-cube $\sigma$ as $(x_{00},x_{10},x_{01},x_{11})$, where $x_{ij}=\sigma(i,j)$.
  The cycle considered in~\cite[Example~4.10]{GY26} is $\alpha=(a,e)-(b,e)+(b,f)-(a,f)$.
  Define $\beta=-(a,c,a,e)+(b,c,b,e)-(b,c,b,f)+(a,c,a,f)$.
  All four terms are order-preserving $2$-cubes.
  In the normalized cubical chain complex, $\partial_2^\square(u,c,u,v)=(u,c)+(c,v)-(u,v)$ for $u\in\{a,b\}$ and $v\in\{e,f\}$, since $(u,u)$ is degenerate.
  Consequently,
  \begin{equation*}
    \partial_2^\square\beta=(a,e)-(b,e)+(b,f)-(a,f)=\alpha.
  \end{equation*}
  Thus $\alpha$ is a boundary.

  Moreover, $\Kc(X)$ is the join of three copies of $S^0$, so $\lvert\Kc(X)\rvert$ is homeomorphic to $S^2$.
  Hence Corollary~\ref{cor:cubical-simplicial-homology} gives $H_1^\square(X)=0$, contrary to the conclusion of that example.
\end{rem}

For finite posets with integer coefficients, homotopy invariance was established in~\cite[Theorem~4.3]{GY26}.
The following extends the result to arbitrary posets and coefficients.

\begin{cor}\label{cor:cubical-homotopy-invariance}
  Let $u,v\colon P\to Q$ be poset maps which are discretely homotopic, and let $A$ be an abelian group.
  Then
  \begin{equation*}
    u_*^\square=v_*^\square\colon H_n^\square(P;A)\longrightarrow H_n^\square(Q;A)
  \end{equation*}
  for every $n\geq0$.
  In particular, discretely homotopy equivalent posets have isomorphic cubical homology groups with coefficients in $A$.
\end{cor}

\section{The discrete Hurewicz homomorphism}\label{sec:discrete-hurewicz}
In this section, we define the discrete Hurewicz homomorphism for posets using the comparison isomorphisms established in the preceding sections.
We give an explicit cubical formula for this homomorphism, correcting the formula in~\cite[Section~5]{GY26}.
We also compare our constructions with those of Kishimoto and Tong.

Let $(P,p_0)$ be a pointed poset and let $n\geq1$.
Let $\theta_{P,n}\colon H_n^\square(P)\xrightarrow{\cong}H_n(|\Kc(P)|;\Zb)$ be the natural isomorphism obtained from Corollary~\ref{cor:cubical-simplicial-homology}.
Let $h_n\colon\pi_n(|\Kc(P)|,p_0)\longrightarrow H_n(|\Kc(P)|;\Zb)$ denote the classical Hurewicz homomorphism.

\begin{defi}\label{def:discrete-hurewicz}
  Define the \emph{discrete Hurewicz homomorphism}
  by
  \begin{equation*}
    h_n^D=\theta_{P,n}^{-1}\circ h_n\circ\rho_{P,n}\colon\pi_n^D(P,p_0)\longrightarrow H_n^\square(P).
  \end{equation*}
\end{defi}
The map $h_n^D$ is a natural group homomorphism, since $\rho_{P,n}$ and $\theta_{P,n}$ are natural isomorphisms and $h_n$ is natural.
We now give an explicit cubical formula for $h_n^D$.
To associate cubical chains with finite-support maps on $\Zb^n$, we first parametrize each elementary interval of $\Zb$ by an order-preserving map from $Q_1$.
For $m\in\Zb$, define an order-preserving map $\iota_m\colon Q_1\to\Zb$ by
\begin{equation*}
  \iota_m(\epsilon)=
  \begin{cases}
    m+\epsilon,   & m\text{ is even}, \\
    m+1-\epsilon, & m\text{ is odd}.
  \end{cases}
\end{equation*}
Thus, $\iota_m$ is an order isomorphism from $Q_1$ onto the subposet $\{m,m+1\}$ of $\Zb$.
For $x=(x_1,\ldots,x_n)\in\Zb^n$, let $\iota_x=\iota_{x_1}\times\cdots\times\iota_{x_n}\colon Q_n\longrightarrow\Zb^n$.

\begin{defi}
  Let $(P,p_0)$ be a pointed poset, let $n\geq1$, and let $f\colon\Zb^n\to P$ be a poset map with finite support.
  For $x=(x_1,\ldots,x_n)\in\Zb^n$, set $f_x=f\circ\iota_x\colon Q_n\longrightarrow P$.
  Define the associated cubical chain by
  \begin{equation*}
    z^\square(f)=\sum_{x\in\Zb^n}\varepsilon(x)f_x\in C_n^\square(P),
  \end{equation*}
  where $\varepsilon(x)=(-1)^{x_1+\cdots+x_n}$.
\end{defi}
For an integer $r\geq0$, write $B_r^n=\{-r,\ldots,r\}^n$, with the order induced from $\Zb^n$.
Since $f$ has finite support, the sum defining $z^\square(f)$ has only finitely many nonzero terms in $C_n^\square(P)$, as constant $n$-cubes are degenerate for $n\geq1$.

\begin{rem}\label{rem:GY-hurewicz-formula}
  The construction in~\cite[Section~5]{GY26} uses the maps $f^x(y)=f(x+y)$ without orientation signs.
  Two points require some care in this construction.

  First, the maps $f^x$ need not be order-preserving.
  For example, let $P=\{p<q\}$ and define $f\colon\Zb\to P$ by $f(1)=q$ and $f(t)=p$ for $t\neq1$.
  Then $f$ is order-preserving, but $f^1$ is not, since $f^1(0)=q$ and $f^1(1)=p$.
  This motivates replacing $f^x$ with the order-preserving maps $f_x=f\circ\iota_x$.

  Second, even after this replacement, orientation signs are necessary to obtain a cycle.
  Indeed, in the same example, $f_0=f_1=(p,q)$, so $\partial_1^\square(f_0+f_1)=2([q]-[p])\neq0$.
  This motivates introducing the signs $\varepsilon(x)=(-1)^{x_1+\cdots+x_n}$.
  In the present example, the signed sum satisfies $z^\square(f)=f_0-f_1=0$.
\end{rem}

For an even integer $R\geq2$, put
\begin{equation*}
  \begin{aligned}
    \partial B_R^n & =\{x\in B_R^n\mid x_i=-R\text{ or }x_i=R \text{ for some }i\}, \\
    \Lambda_R^n    & =\{-R,\ldots,R-1\}^n.
  \end{aligned}
\end{equation*}
Define the cubical chain
\begin{equation*}
  c_R^\square=\sum_{x\in\Lambda_R^n}\varepsilon(x)\iota_x\in C_n^\square(B_R^n),
\end{equation*}
where each $\iota_x$ is regarded as a cube in $B_R^n$.

\begin{lem}\label{lem:fundamental-cubical-cycle}
  Let $(P,p_0)$ be a pointed poset, let $n\geq1$, and let $f\colon\Zb^n\to P$ be a poset map with finite support.
  Then $\partial_n^\square z^\square(f)=0$.
\end{lem}
\begin{proof}
  Choose an even integer $R\geq2$ such that $\supp(f)\subseteq\{-R+1,\ldots,R-1\}^n$, and write $f_B=f|_{B_R^n}$.
  If $x\notin\Lambda_R^n$, then $f_x$ is constant at $p_0$.
  Hence $z^\square(f)=(f_B)_\#^\square(c_R^\square)$.
  Since $(f_B)_\#^\square$ is a chain map, it suffices to show that $(f_B)_\#^\square(\partial_n^\square c_R^\square)=0$.
  By the definition of the cubical boundary,
  \begin{equation*}
    \partial_n^\square c_R^\square=\sum_{x\in\Lambda_R^n}\varepsilon(x)\partial_n^\square\iota_x=\sum_{x\in\Lambda_R^n}\varepsilon(x)\sum_{j=1}^n(-1)^j\left(f_j^0\iota_x-f_j^1\iota_x\right).
  \end{equation*}

  Let $e_i$ denote the $i$-th standard coordinate vector.
  For $x,x+e_i\in\Lambda_R^n$, the definitions of $\iota_{x_i}$ and $\iota_{x_i+1}$ give $\iota_{x_i}(1)=\iota_{x_i+1}(1)=x_i+1$ if $x_i$ is even, and $\iota_{x_i}(0)=\iota_{x_i+1}(0)=x_i+1$ if $x_i$ is odd.
  Thus, putting
  \begin{equation*}
    \alpha_i(x)=
    \begin{cases}
      1, & x_i\text{ is even}, \\
      0, & x_i\text{ is odd},
    \end{cases}
  \end{equation*}
  the common face of $\iota_x$ and $\iota_{x+e_i}$ is $f_i^{\alpha_i(x)}\iota_x=f_i^{\alpha_i(x)}\iota_{x+e_i}$.
  Its contributions to the above sum are
  \begin{equation*}
    \begin{aligned}
       & (-1)^{i+\alpha_i(x)}\varepsilon(x)f_i^{\alpha_i(x)}\iota_x+(-1)^{i+\alpha_i(x)}
      \varepsilon(x+e_i)f_i^{\alpha_i(x)}\iota_{x+e_i}                                              \\
       & =(-1)^{i+\alpha_i(x)}\bigl(\varepsilon(x)+\varepsilon(x+e_i)\bigr)f_i^{\alpha_i(x)}\iota_x \\
       & =0,
    \end{aligned}
  \end{equation*}
  since $\varepsilon(x+e_i)=-\varepsilon(x)$.
  Thus all interior faces cancel, and only the faces contained in $\partial B_R^n$ remain.
  Consequently, $\partial_n^\square c_R^\square\in C_{n-1}^\square(\partial B_R^n)$.
  Since $f_B$ is constant at $p_0$ on $\partial B_R^n$, for $n\geq2$ the image $(f_B)_\#^\square(\partial_n^\square c_R^\square)$ is a sum of degenerate $(n-1)$-cubes and hence vanishes.

  For $n=1$, we have
  \begin{equation*}
    \partial_1^\square z^\square(f)=(f_B)_\#^\square\left(\sum_{m=-R}^{R-1}([m+1]-[m])\right)=[f(R)]-[f(-R)]=0.
  \end{equation*}
  Therefore $\partial_n^\square z^\square(f)=0$ for every $n\geq1$.
\end{proof}

By Lemma~\ref{lem:fundamental-cubical-cycle}, $z^\square(f)$ determines a homology class
in $H_n^\square(P)$.
To identify this class with $h_n^D([f])$, we first construct a geometric representative
of $\rho_{P,n}([f])$.
Throughout, we identify $S^n$ with $[0,1]^n/\partial[0,1]^n$, oriented by the standard coordinate order.

For an even integer $R\geq2$, define
\begin{equation*}
  \kappa_R\colon\lvert\Kc(B_R^n)\rvert\longrightarrow[-R,R]^n,\qquad\kappa_R\left(\sum_v t_v[v]\right)=\sum_v t_vv.
\end{equation*}
By translation and rescaling of the homeomorphism in \cite[Definition~3.6 and Lemma~3.7]{LT04}, this is a homeomorphism.
Moreover, it maps $\lvert\Kc(\partial B_R^n)\rvert$ onto $\partial[-R,R]^n$.
Composing its inverse with the affine homeomorphism
\begin{equation*}
  [0,1]^n\longrightarrow[-R,R]^n,\qquad t\longmapsto 2Rt-R\mathbf1,
\end{equation*}
where $\mathbf1=(1,\ldots,1)$, we obtain a homeomorphism of pairs $J_R\colon([0,1]^n,\partial[0,1]^n)\longrightarrow(\lvert\Kc(B_R^n)\rvert,\lvert\Kc(\partial B_R^n)\rvert)$.
We equip $\lvert\Kc(B_R^n)\rvert$ with the orientation induced by the standard orientation of $[-R,R]^n$ via $\kappa_R$.
With this convention, $J_R$ is orientation-preserving.

Now let $f\colon\Zb^n\to P$ be a poset map with finite support.
Choose an even integer $R\geq2$ such that $\supp(f)\subseteq\{-R+1,\ldots,R-1\}^n$, and put $f_B=f|_{B_R^n}$.
Since $f_B$ takes the value $p_0$ on $\partial B_R^n$, the composite
\begin{equation*}
  [0,1]^n\xrightarrow{J_R}\lvert\Kc(B_R^n)\rvert\xrightarrow{\lvert\Kc(f_B)\rvert}\lvert\Kc(P)\rvert
\end{equation*}
maps $\partial[0,1]^n$ to $p_0$.
It therefore induces a based map
\begin{equation*}
  \overline f_R\colon S^n\longrightarrow\lvert\Kc(P)\rvert,\qquad\overline f_R([t])=\lvert\Kc(f_B)\rvert(J_R(t)).
\end{equation*}

\begin{lem}\label{lem:geometric-representative}
  Let $f\colon\Zb^n\to P$ be a finite-support poset map, and let $R\geq2$ be even with $\supp(f)\subseteq\{-R+1,\ldots,R-1\}^n$.
  Then
  \begin{equation*}
    \rho_{P,n}([f])=[\overline f_R].
  \end{equation*}
\end{lem}
\begin{proof}
  Put $u=T_Rf$ and $u_{2R}=u|_{I_{2R}^n}$.
  Since $R$ is even, translation gives an order isomorphism $s_R\colon B_R^n\longrightarrow I_{2R}^n$ defined by $s_R(x)=x+R\mathbf1$ which satisfies $u_{2R}\circ s_R=f_B$.
  Let $b_{2R}\colon\lvert\Kc(I_{2R}^n)\rvert\to[0,1]^n$ be the homeomorphism of \cite[Definition~3.6]{LT04}.
  By the definitions of $b_{2R}$ and $\kappa_R$, we have $b_{2R}\circ\lvert\Kc(s_R)\rvert=\frac{\kappa_R+R\mathbf1}{2R}$,
  hence $b_{2R}^{-1}=\lvert\Kc(s_R)\rvert\circ J_R$.

  By the construction of $\Delta_{P,n}$ in \cite[Section~4]{LT04} and the naturality of the McCord map, we have
  \begin{equation*}
    \begin{aligned}
      (\mu_P)_*^{-1}\Delta_{P,n}([u]) & =[\lvert\Kc(u_{2R})\rvert\circ b_{2R}^{-1}]  \\
                                      & =[\lvert\Kc(u_{2R}\circ s_R)\rvert\circ J_R] \\
                                      & =[\lvert\Kc(f_B)\rvert\circ J_R]             \\
                                      & =[\overline f_R].
    \end{aligned}
  \end{equation*}
  Since $\Phi_P([f])=[u]$, we have $\rho_{P,n}([f])=(\mu_P)_*^{-1}\Delta_{P,n}([u])=[\overline f_R]$.
\end{proof}

\begin{lem}\label{lem:fundamental-cycle-comparison}
  Let $(P,p_0)$ be a pointed poset, let $n\geq1$, and let $f\colon\Zb^n\to P$ be a poset map with finite support.
  Choose an even integer $R\geq2$ such that $\supp(f)\subseteq\{-R+1,\ldots,R-1\}^n$.
  Then
  \begin{equation*}
    \theta_{P,n}[z^\square(f)]=(\overline f_R)_*[S^n]
  \end{equation*}
  in $H_n(\lvert\Kc(P)\rvert;\Zb)$.
\end{lem}
\begin{proof}
  Put $q_R=\Theta_{B_R^n}(c_R^\square)$.
  Since $\Theta$ is a chain map and $\partial_n^\square c_R^\square$ is supported on $\partial B_R^n$, we have
  \begin{equation*}
    \partial_n^\Delta q_R=\Theta_{B_R^n}(\partial_n^\square c_R^\square)\in C_{n-1}^\Delta(\Kc(\partial B_R^n)).
  \end{equation*}
  Hence $q_R$ is a relative simplicial cycle for the pair $(\Kc(B_R^n),\Kc(\partial B_R^n))$.

  Recall that $\Theta$ is defined by
  \begin{equation*}
    \Theta(\sigma)=\sum_{\pi\in S_n}\sgn(\pi)[\sigma(v_0^\pi),\ldots,\sigma(v_n^\pi)],
  \end{equation*}
  where $v_0^\pi=(0,\ldots,0)$ and $v_k^\pi=e_{\pi(1)}+\cdots+e_{\pi(k)}$ for $1\leq k\leq n$.
  Thus $\Theta(\iota_x)$ gives an oriented triangulation of the unit cube $x+[0,1]^n$.
  Since the orientation sign of $\iota_x$ is $\varepsilon(x)$, the chain $\varepsilon(x)\Theta(\iota_x)$ has the standard positive orientation.
  The unit cubes $x+[0,1]^n$ cover $[-R,R]^n$, and their triangulations agree along common faces.
  Consequently,
  \begin{equation*}
    q_R=\sum_{x\in\Lambda_R^n}\varepsilon(x)\Theta(\iota_x)
  \end{equation*}
  represents the positive relative fundamental class with respect to the orientation induced by $\kappa_R$.

  Let $\alpha=[[0,1]^n,\partial[0,1]^n]\in H_n([0,1]^n,\partial[0,1]^n;\Zb)$.
  Viewing each oriented simplex as an affine singular simplex, we may regard $q_R$ as a relative singular cycle.
  Since $J_R$ is orientation-preserving, we obtain $[q_R]=(J_R)_*\alpha$.

  By the naturality of $\Theta$, we have $\Theta_P(z^\square(f))=\Theta_P((f_B)_\#^\square(c_R^\square))=(f_B)_\#^\Delta(q_R)$.
  Let $j\colon H_n(\lvert\Kc(P)\rvert;\Zb)\longrightarrow H_n(\lvert\Kc(P)\rvert,\{p_0\};\Zb)$ be the natural homomorphism and let $\pi\colon[0,1]^n\to S^n$ denote the quotient map.
  By the definition of $\overline f_R$, we have $\lvert\Kc(f_B)\rvert\circ J_R=\overline f_R\circ\pi$.
  Consequently,
  \begin{equation*}
    \begin{aligned}
      j\bigl(\theta_{P,n}[z^\square(f)]\bigr) & =(\lvert\Kc(f_B)\rvert)_*[q_R]         \\
                                              & =(\lvert\Kc(f_B)\rvert)_*(J_R)_*\alpha \\
                                              & =(\overline f_R)_*\pi_*\alpha          \\
                                              & =j\bigl((\overline f_R)_*[S^n]\bigr).
    \end{aligned}
  \end{equation*}
  Since $j$ is an isomorphism for $n\geq1$, we have $\theta_{P,n}[z^\square(f)]=(\overline f_R)_*[S^n]$.
\end{proof}

\begin{thm}\label{thm:hurewicz-comparison}
  Let $(P,p_0)$ be a pointed poset and let $n\geq1$.
  For every finite-support poset map $f\colon\Zb^n\to P$, the discrete Hurewicz homomorphism is given by
  \begin{equation*}
    h_n^D([f])=[z^\square(f)].
  \end{equation*}
  In particular, $[z^\square(f)]$ depends only on the discrete homotopy class $[f]$.
\end{thm}
\begin{proof}
  Choose an even integer $R\geq2$ such that $\supp(f)\subseteq\{-R+1,\ldots,R-1\}^n$.
  By Lemmas~\ref{lem:fundamental-cycle-comparison} and~\ref{lem:geometric-representative}, we have
  \begin{equation*}
    \theta_{P,n}[z^\square(f)]=(\overline f_R)_*[S^n]=h_n([\overline f_R])=h_n(\rho_{P,n}([f])).
  \end{equation*}
  Since $\theta_{P,n}$ is an isomorphism, the definition of $h_n^D$ yields $[z^\square(f)]=h_n^D([f])$.
  The final assertion follows from the well-definedness of $h_n^D$.
\end{proof}

\begin{cor}\label{cor:discrete-hurewicz}
  Let $(P,p_0)$ be a pointed poset.
  If $\lvert\Kc(P)\rvert$ is path-connected, the discrete Hurewicz homomorphism induces an isomorphism
  \begin{equation*}
    \pi_1^D(P,p_0)_{\mathrm{ab}}\xrightarrow{\cong}H_1^\square(P).
  \end{equation*}
  Let $n\geq2$, and suppose that $\lvert\Kc(P)\rvert$ is
  $(n-1)$-connected.
  Then $H_i^\square(P)=0$ $(0<i<n)$, and
  \begin{equation*}
    h_n^D\colon\pi_n^D(P,p_0)\xrightarrow{\cong}H_n^\square(P)
  \end{equation*}
  is an isomorphism.
\end{cor}

We now compare our constructions with those of Kishimoto and Tong~\cite{KT26}.
Recall that $C(P)$ is a symmetric cubical set and that its normalized cubical chain complex is $C_*^\square(P)$.
In particular, $H_n(C(P))=H_n^\square(P)$.

\begin{prop}\label{prop:KT-comparison}
  Let $(P,p_0)$ be a pointed poset and let $n\geq1$.
  There is a natural group isomorphism
  \begin{equation*}
    \eta_{P,n}\colon\pi_n^D(P,p_0)\xrightarrow{\cong}\pi_n^\delta(C(P),p_0),
  \end{equation*}
  where $\pi_n^\delta$ denotes the discrete homotopy group of~\cite{KT26}.
  Moreover, under the identification $H_n(C(P))=H_n^\square(P)$, we have
  \begin{equation*}
    h_n^D=h_n^\delta\circ\eta_{P,n},
  \end{equation*}
  where $h_n^\delta$ denotes the corresponding discrete Hurewicz homomorphism.
\end{prop}
\begin{proof}
  Let $f\colon\Zb^n\to P$ be a finite-support poset map.
  Choose an even integer $R\geq2$ such that
  $\supp(f)\subseteq\{-R+1,\ldots,R-1\}^n$.
  Define an $n$-grid $\mathfrak{g}_R(f)$ of size $(2R,\ldots,2R)$ in $C(P)$ in the sense of~\cite[Section~3]{KT26} by $\mathfrak{g}_R(f)(x_1+R+1,\ldots,x_n+R+1)=f\circ\iota_x$ for $x\in\Lambda_R^n$, with the direction functions
  \begin{equation*}
    s_i(j)=
    \begin{cases}
      0, & j\text{ is odd},  \\
      1, & j\text{ is even},
    \end{cases}
    \qquad 1\leq j\leq 2R.
  \end{equation*}
  The required face relations follow from the definition of $\iota_x$.
  Since $f$ is constant at $p_0$ on $\partial B_R^n$, the grid $\mathfrak{g}_R(f)$ is spherical.

  Enlarging $R$ to a larger even integer amounts to inserting degenerate slices and hence does not change the grid homotopy class.
  Given a finite-support discrete homotopy $H\colon\Zb^n\times I_p\to P$ from $f$ to $g$, choose an even integer $R\geq2$ such that $\supp(H(-,t))\subseteq\{-R+1,\ldots,R-1\}^n$ for all $0\leq t\leq p$.
  For each $0\leq t<p$, the $(n+1)$-cubes $H\circ(\iota_x\times\iota_t)$ for $x\in\Lambda_R^n$ give a $1$-homotopy between $\mathfrak{g}_R(H(-,t))$ and $\mathfrak{g}_R(H(-,t+1))$.
  Thus the assignment $\eta_{P,n}([f])=[\mathfrak{g}_R(f)]$ is well-defined.

  To prove surjectivity, consider a spherical $n$-grid in $C(P)$.
  Such a grid determines a vertex map on a product of oriented paths.
  In each coordinate, insert degenerate slices according to the rule
  \begin{equation*}
    \begin{aligned}
      a\longrightarrow b
       & \quad\rightsquigarrow\quad
      a\longrightarrow b\longleftarrow b, \\
      a\longleftarrow b
       & \quad\rightsquigarrow\quad
      a\longrightarrow a\longleftarrow b,
    \end{aligned}
  \end{equation*}
  where $a$ and $b$ denote the restrictions of the vertex map to the two ends of a slice.
  By inserting further pairs of degenerate slices at the boundary, we obtain a grid homotopic to the original one, of size $(2R,\ldots,2R)$ for some even integer $R\geq2$, with alternating directions starting with the positive direction in each coordinate.
  Its vertex map is therefore a poset map $u\colon B_R^n\to P$.
  Since $u$ is constant at $p_0$ on $\partial B_R^n$, extension by $p_0$ gives a finite-support poset map $f\colon\Zb^n\to P$ whose associated grid is precisely $\mathfrak{g}_R(f)$.
  Hence $\eta_{P,n}$ is surjective.

  To prove injectivity, let $a$ be a spherical $n$-grid in $C(P)$ of size $(l_1,\ldots,l_n)$.
  Triangulating its elementary cubes according to the direction functions and gluing along common faces, we obtain a continuous map $F_a\colon[0,l_1]\times\cdots\times[0,l_n]\longrightarrow\lvert\Kc(P)\rvert$ which induces a based map $\overline{F}_a\colon S^n\to\lvert\Kc(P)\rvert$.
  Inserting or deleting a degenerate slice corresponds to a coordinatewise collapse, and a $1$-homotopy of grids induces a based homotopy by the same triangulation construction.
  Thus we obtain a well-defined map $\Gamma_{P,n}\colon\pi_n^\delta(C(P),p_0)\longrightarrow\pi_n(\lvert\Kc(P)\rvert,p_0)$ given by $[a]\longmapsto[\overline{F}_a]$.
  By Lemma~\ref{lem:geometric-representative}, we have
  \begin{equation*}
    \Gamma_{P,n}(\eta_{P,n}([f]))=[\overline f_R]=\rho_{P,n}([f]).
  \end{equation*}
  Since $\rho_{P,n}$ is injective, so is $\eta_{P,n}$.

  By~\cite[Lemma~3.14]{KT26}, multiplication of grid homotopy classes can be represented by concatenation along the first coordinate after suitable refinements.
  Hence $\Gamma_{P,n}$ is a group homomorphism.
  Since $\eta_{P,n}$ is bijective and $\Gamma_{P,n}\circ\eta_{P,n}=\rho_{P,n}$ is a group isomorphism, both $\Gamma_{P,n}$ and $\eta_{P,n}$ are group isomorphisms.
  The naturality of $\eta_{P,n}$ follows directly from its construction.

  Finally, since $s_i(x_i+R+1)\equiv x_i\pmod{2}$, the signed sum defining the discrete Hurewicz homomorphism in~\cite[Section~6]{KT26}, applied to $\mathfrak{g}_R(f)$, is
  \begin{equation*}
    \sum_{x\in\Lambda_R^n}(-1)^{x_1+\cdots+x_n}f_x=z^\square(f).
  \end{equation*}
  The desired identity follows from Theorem~\ref{thm:hurewicz-comparison}.
\end{proof}

Combining Proposition~\ref{prop:KT-comparison} with Definition~\ref{def:discrete-hurewicz}, we obtain the following commutative diagram:
\begin{equation*}
  \xymatrix@C=4em@R=3em{
  \pi_n^\delta(C(P),p_0)\ar[r]^{h_n^\delta}& H_n(C(P)) \\
  \pi_n^D(P,p_0)\ar[u]^{\eta_{P,n}}_{\cong}\ar[d]_{\rho_{P,n}}^{\cong}\ar[r]^{h_n^D}& H_n^\square(P)\ar@{=}[u]\ar[d]^{\theta_{P,n}}_{\cong} \\
  \pi_n(\lvert\Kc(P)\rvert,p_0)\ar[r]^{h_n}& H_n(\lvert\Kc(P)\rvert;\Zb).
  }
\end{equation*}
In particular, the Hurewicz isomorphisms in Corollary~\ref{cor:discrete-hurewicz} also follow from the Hurewicz theorem for quasisymmetric cubical sets~\cite[Theorem~1.3]{KT26}.

\begin{rem}\label{rem:LWYZ-comparison}
  Let $G_P$ be the loopless digraph with vertex set $P$ and a directed edge from $x$ to $y$ whenever $x<y$, and let $N_1G_P$ be its cubical nerve~\cite{EIXYZ26,KT26}.
  By transitivity of the order on $P$, a map from a directed cube to $G_P$ is precisely a poset map from the corresponding $Q_n$ to $P$.
  Hence there is a natural isomorphism of cubical sets $C(P)\cong N_1G_P$.
  By~\cite[Proposition~7.18]{KT26}, the discrete homotopy groups of $N_1G_P$ are naturally isomorphic to the homotopy groups $\overline{\pi}_n(G_P,p_0)$ introduced in~\cite{LWYZ24}.
  Thus Proposition~\ref{prop:KT-comparison} gives natural isomorphisms $\pi_n^D(P,p_0)\cong\pi_n^\delta(C(P),p_0)\cong\overline{\pi}_n(G_P,p_0)$.

  Eldridge, Ivanov, Xu, Yau, and Zhang~\cite[Sections~2.4 and~2.5]{EIXYZ26} proved that $\overline{\pi}_n(G,v)\cong\pi_n(\lvert N_1G\rvert,v)$ naturally in the pointed digraph $(G,v)$.
  Taking $G=G_P$, we obtain a natural isomorphism $\pi_n^D(P,p_0)\cong\pi_n(\lvert C(P)\rvert,p_0)$.

  Moreover, $H_n^\square(P)$ is naturally isomorphic to the singular cubical homology group $QH_n(G_P)$.
  Under these identifications, the discrete Hurewicz homomorphism $h_n^D$ agrees with the homomorphism from $\overline{\pi}_n(G_P,p_0)$ to $QH_n(G_P)$ considered in~\cite{TWYZ26,KT26}.
\end{rem}

\section{Face posets and applications to $k$-parabolic subspace arrangements}\label{sec:face-poset-applications}
In this section, we recall the basic facts about face posets of finite regular CW complexes and relate their discrete homotopy and homology groups to those of the underlying spaces.
For a general reference on face posets, see~\cite{Bjo95,Wac07}.

Let $X$ be a finite regular CW complex. Its \emph{face poset} $\Fc(X)$ is the set of nonempty open cells, ordered by
\begin{equation*}
  \sigma\leq\tau\quad\Longleftrightarrow\quad\overline\sigma\subseteq\overline\tau.
\end{equation*}
The order complex $\Kc(\Fc(X))$ gives a barycentric subdivision of $X$.
Choose a subdivision homeomorphism $b_X\colon\lvert\Kc(\Fc(X))\rvert\xrightarrow{\cong}X$ that sends the vertex corresponding to each $0$-cell to that $0$-cell.
We use the same notation for a $0$-cell, its unique point in $X$, and its corresponding vertex in $\Kc(\Fc(X))$.

Corollaries~\ref{cor:discrete-classical-homotopy} and~\ref{cor:cubical-simplicial-homology}, together with the homeomorphism $b_X$ and the naturality of the ordinary Hurewicz homomorphism, yield the following corollary.
\begin{cor}\label{cor:regular-CW-face-poset}
  Let $X$ be a finite regular CW complex, let $\sigma_0$ be a $0$-cell of $X$, and let $A$ be an abelian group.
  Then there are isomorphisms
  \begin{equation*}
    \pi_n^D\bigl(\Fc(X),\sigma_0\bigr)\cong\pi_n(X,\sigma_0)\qquad(n\geq1)
  \end{equation*}
  and
  \begin{equation*}
    H_n^\square\bigl(\Fc(X);A\bigr)\cong H_n(X;A)\qquad(n\geq0).
  \end{equation*}
  Moreover, for $A=\Zb$, the discrete Hurewicz homomorphism corresponds to the ordinary Hurewicz homomorphism under these isomorphisms for every $n\geq1$.
\end{cor}

We recall the $k$-parabolic subspace arrangements following~\cite{BSW11}.
For background on hyperplane and subspace arrangements, see~\cite{Bjo94,OT92,Sta07}, and for finite reflection groups, see~\cite{Hum90}.

\begin{defi}
  A \emph{subspace arrangement} in a finite-dimensional real vector space $V$ is a finite collection $\Ac$ of proper linear subspaces such that no member properly contains another.
  We denote its \emph{complement} by $M(\Ac)$.
\end{defi}

Let $W$ be a finite real reflection group of rank $n$, acting on its essential $n$-dimensional Euclidean reflection representation $V$.
Fix a set $S$ of simple reflections, so $|S|=n$, and let $D$ be the Coxeter diagram on $S$.

\begin{defi}
  For $I\subseteq S$, the subgroup $W_I=\langle I\rangle$ is called a \emph{standard parabolic subgroup}.
  A \emph{parabolic subgroup} is a conjugate $wW_Iw^{-1}$, where $w\in W$ and $I\subseteq S$.
  Its rank is defined by $|I|$.
  Such a subgroup is \emph{irreducible} if the induced Coxeter diagram $D[I]$ is connected.
\end{defi}

For a subgroup $G\subseteq W$, let
\begin{equation*}
  \Fix(G)=\{x\in V\mid gx=x\text{ for all }g\in G\}.
\end{equation*}
For any parabolic subgroup $G=wW_Iw^{-1}$, we have $\operatorname{codim}_V\Fix(G)=|I|$ (see~\cite{Hum90,BI99}).

\begin{defi}
  For $2\leq k\leq n$, let $\Pc_{n,k}(W)$ be the collection of irreducible parabolic subgroups of rank $k-1$.
  The associated \emph{$k$-parabolic subspace arrangement} is
  \begin{equation*}
    \Wc_{n,k}(W)=\{\Fix(G)\mid G\in\Pc_{n,k}(W)\}.
  \end{equation*}
\end{defi}

Henceforth, assume $3\leq k\leq n$.
Every member of $\Wc_{n,k}(W)$ has codimension $k-1$.
We do not assume that $W$ is irreducible, so the arrangement may be empty.

Let $\Hc(W)$ denote the Coxeter arrangement of $W$, consisting of its reflecting hyperplanes.
For each $H\in\Hc(W)$, choose a unit normal vector $u_H$ to $H$.

\begin{defi}
  The \emph{$W$-permutahedron} $\operatorname{Perm}(W)$ is the zonotope
  \begin{equation*}
    \operatorname{Perm}(W)=\sum_{H\in\Hc(W)}\left[-\frac{u_H}{2},\frac{u_H}{2}\right]\subseteq V,
  \end{equation*}
  where the sum denotes the Minkowski sum of line segments.
\end{defi}

The nonempty faces of $\operatorname{Perm}(W)$, including the polytope itself, are indexed by parabolic cosets $wW_I$, where $w\in W$ and $I\subseteq S$ (see~\cite{BSW11}).
The face corresponding to $wW_I$ has dimension $|I|$, and inclusion of faces corresponds to inclusion of cosets.
Following Severs and White~\cite{SW12}, let $\operatorname{Perm}_k(W)$ be the collection of faces of $\operatorname{Perm}(W)$ indexed by parabolic cosets $wW_I$ such that
\begin{equation}\label{eq:k-parabolic-admissible-faces}
  |C|\leq k-2\qquad\text{for every connected component }C\text{ of }D[I].
\end{equation}
Equivalently, $I$ contains no subset $J$ of cardinality $k-1$ for which $D[J]$ is connected.
Since this condition is preserved under taking subsets of $I$, these faces form a subcomplex of $\operatorname{Perm}(W)$.

\begin{figure}[htbp]
  \centering
  \begin{minipage}[c]{0.52\textwidth}
    \centering
    \begin{tikzpicture}[scale=1.02,every node/.style={font=\small}]
      \foreach \i in {0,...,5} {\coordinate (v\i) at ({1.65*cos(90-60*\i)},{1.65*sin(90-60*\i)});}

      \fill[black!4]
      (v0)--(v1)--(v2)--(v3)--(v4)--(v5)--cycle;

      \draw[line width=1.5pt,red!70!black](v0)--node[midway,sloped,above=0pt,font=\scriptsize,black]{$eW_{\{s_1\}}$}(v1);

      \draw[thick](v1)--node[midway,right=0pt,font=\scriptsize]{$s_1W_{\{s_2\}}$}(v2);

      \draw[thick](v2)--node[midway,sloped,below=0pt,font=\scriptsize]{$s_1s_2W_{\{s_1\}}$}(v3);

      \draw[thick](v3)--node[midway,sloped,below=0pt,font=\scriptsize]{$s_2s_1W_{\{s_2\}}$}(v4);

      \draw[thick](v4)--node[midway,left=0pt,font=\scriptsize]{$s_2W_{\{s_1\}}$}(v5);

      \draw[line width=1.5pt,red!75!black](v5)--node[midway,sloped,above=0pt,font=\scriptsize,black]{$eW_{\{s_2\}}$}(v0);

      \foreach \i in {0,...,5}
      \fill (v\i) circle (1.5pt);

      \node[above=2pt] at (v0) {$e$};
      \node[right=2pt] at (v1) {$s_1$};
      \node[right=2pt] at (v2) {$s_1s_2$};
      \node[below=2pt] at (v3) {$w_0$};
      \node[left=2pt] at (v4) {$s_2s_1$};
      \node[left=2pt] at (v5) {$s_2$};

      \node at (0,0) {$W_S=W$};
    \end{tikzpicture}

    \par\smallskip
    {\small\textbf{Type $A_2$}}
  \end{minipage}
  \hfill
  \begin{minipage}[c]{0.45\textwidth}
    \centering
    \begin{tikzpicture}[x={(0.86cm,-0.43cm)},y={(0.57cm,0.63cm)},z={(0cm,0.69cm)},line join=round,line width=0.6pt]
      \filldraw[fill=black!6](0,-2,-1)--(0,-1,-2)--(1,0,-2)--(2,0,-1)--(2,-1,0)--(1,-2,0)--cycle;

      \filldraw[fill=black!6](2,0,1)--(2,1,0)--(1,2,0)--(0,2,1)--(0,1,2)--(1,0,2)--cycle;

      \filldraw[fill=blue!23](2,-1,0)--(2,0,-1)--(2,1,0)--(2,0,1)--cycle;

      \filldraw[fill=black!6](-2,-1,0)--(-1,-2,0)--(0,-2,1)--(0,-1,2)--(-1,0,2)--(-2,0,1)--cycle;

      \filldraw[fill=blue!23](0,-2,-1)--(1,-2,0)--(0,-2,1)--(-1,-2,0)--cycle;

      \filldraw[fill=blue!23](0,-1,2)--(1,0,2)--(0,1,2)--(-1,0,2)--cycle;

      \filldraw[fill=black!6](0,-2,1)--(1,-2,0)--(2,-1,0)--(2,0,1)--(1,0,2)--(0,-1,2)--cycle;

      \node[rotate=-20,font=\scriptsize,fill opacity=0.92,text opacity=1,inner sep=1pt] at (0,-2,0) {$eW_{\{s_1,s_3\}}$};

      \node[
        font=\scriptsize,fill opacity=0.92,text opacity=1,inner sep=1pt] at (1,-1,1) {$eW_{\{s_1,s_2\}}$};

      \draw[line width=1.5pt,red!80!black](1,-2,0)--node[rotate=10,pos=0.6,above=0.2pt,font=\scriptsize,black,inner sep=0.8pt] {$eW_{\{s_2\}}$}(2,-1,0);

      \fill (1,-2,0) circle (1.8pt);
      \node[font=\scriptsize,below left=2pt] at (1,-1.3,0) {$e$};
    \end{tikzpicture}

    \par\smallskip
    {\small\textbf{Type $A_3$}}
  \end{minipage}
  \caption{The $W$-permutahedra of types $A_2$ and $A_3$.}
  \label{fig:W-permutahedra}
\end{figure}
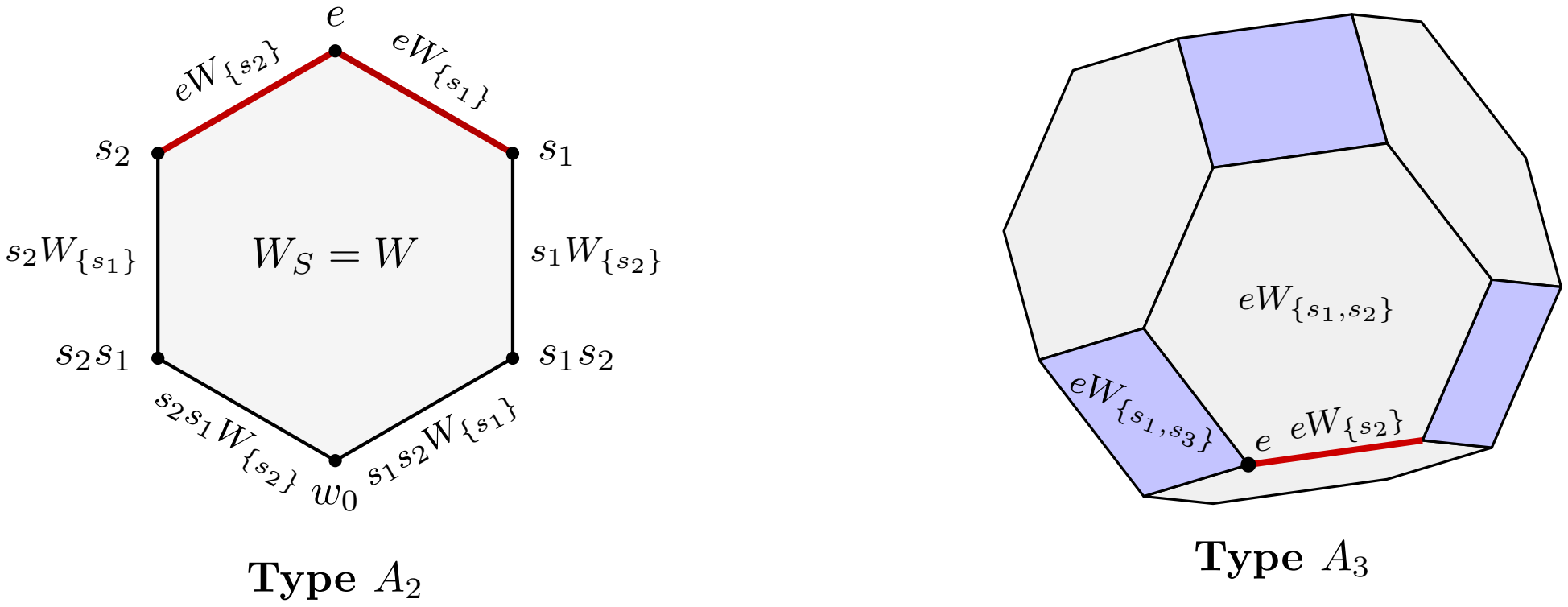

\begin{ex}\label{ex:W-permutahedra}
  Figure~\ref{fig:W-permutahedra} illustrates the $W$-permutahedra of types $A_2$ and $A_3$.
  \begin{enumerate}
    \item Let $W$ be of type $A_2$, so that $W\cong S_3$ with $S=\{s_1,s_2\}$.
          The $W$-permutahedron is a hexagon.
          Its six vertices correspond to the elements of $W$, its six edges to the cosets $wW_{\{s_i\}}$ for $i=1,2$, and its unique two-dimensional face to $W_S=W$.
          Each edge joining $w$ and $ws_i$ corresponds to the coset $wW_{\{s_i\}}$.
          In particular, the two edges incident to the vertex $e$ correspond to $eW_{\{s_1\}}=\{e,s_1\}$ and $eW_{\{s_2\}}=\{e,s_2\}$, highlighted in red in the left panel of Figure~\ref{fig:W-permutahedra}.

    \item Let $W$ be of type $A_3$, so that $W\cong S_4$ with Coxeter diagram
          \begin{equation*}
            s_1-s_2-s_3.
          \end{equation*}
          The $W$-permutahedron is a truncated octahedron with $24$ vertices, $36$ edges, six square faces, and eight hexagonal faces.
          In the right figure, the vertex $e$ corresponds to $eW_\varnothing$, and the highlighted edge corresponds to $eW_{\{s_2\}}$.
          The labeled square and hexagonal faces correspond to $eW_{\{s_1,s_3\}}$ and $eW_{\{s_1,s_2\}}$, respectively.

          For $k=3$, condition~\eqref{eq:k-parabolic-admissible-faces} holds precisely when $I=\varnothing$, $|I|=1$, or $I=\{s_1,s_3\}$.
          Hence $\operatorname{Perm}_3(W)$ consists of all vertices and edges, together with the six square faces.
          The eight hexagonal faces and the three-dimensional cell are excluded.
  \end{enumerate}
\end{ex}

Severs and White~\cite{SW12} prove that $\operatorname{Perm}_k(W)\simeq M(\Wc_{n,k}(W))$.
If $\Wc_{n,k}(W)$ is empty, then $\operatorname{Perm}_k(W)=\operatorname{Perm}(W)$ and $M(\Wc_{n,k}(W))=V$, so both spaces are contractible.
Since $\operatorname{Perm}_k(W)$ is a subcomplex of a polytope, it is a finite regular CW complex.
Let $\Fc_k(W)=\Fc\bigl(\operatorname{Perm}_k(W)\bigr)$ be its face poset.
Thus $\Fc_k(W)$ is the poset of parabolic cosets satisfying \eqref{eq:k-parabolic-admissible-faces}, ordered by inclusion.
In particular, the cosets $wW_\varnothing=\{w\}$ correspond to the vertices of $\operatorname{Perm}_k(W)$.

Choose a homotopy equivalence $e_{W,k}\colon\operatorname{Perm}_k(W)\longrightarrow M\bigl(\Wc_{n,k}(W)\bigr)$, and put $\chi_{W,k}=e_{W,k}\circ b_{\operatorname{Perm}_k(W)}\colon\lvert\Kc(\Fc_k(W))\rvert\longrightarrow M\bigl(\Wc_{n,k}(W)\bigr)$.
Then $\chi_{W,k}$ is a homotopy equivalence.
Corollary~\ref{cor:regular-CW-face-poset}, together with the homotopy equivalence $\chi_{W,k}$, yields the following result.

\begin{cor}\label{cor:k-parabolic-face-poset}
  Let $W$ be a finite real reflection group of rank $n$, let $3\leq k\leq n$, and let $A$ be an abelian group.
  Choose a $0$-cell $\sigma_0$ of $\operatorname{Perm}_k(W)$ and put $x_0=\chi_{W,k}(\sigma_0)$.
  Then there are isomorphisms
  \begin{equation*}
    \pi_q^D\bigl(\Fc_k(W),\sigma_0\bigr)\cong\pi_q\bigl(M(\Wc_{n,k}(W)),x_0\bigr)\qquad(q\geq1)
  \end{equation*}
  and
  \begin{equation*}
    H_q^\square\bigl(\Fc_k(W);A\bigr)\cong H_q\bigl(M(\Wc_{n,k}(W));A\bigr)\qquad(q\geq0).
  \end{equation*}
  Moreover, for $A=\Zb$, the following diagram commutes for every $q\geq1$:

  \begin{equation*}
    \xymatrix@C=3em@R=3em{
    \pi_q^D\bigl(\Fc_k(W),\sigma_0\bigr) \ar[r]^{h_q^D}\ar[d]_{\cong}& H_q^\square\bigl(\Fc_k(W)\bigr)\ar[d]^{\cong} \\
    \pi_q\bigl(M(\Wc_{n,k}(W)),x_0\bigr)\ar[r]^{h_q}& H_q\bigl(M(\Wc_{n,k}(W));\Zb\bigr).
    }
  \end{equation*}
\end{cor}

\begin{cor}\label{cor:k-parabolic-hurewicz}
  Let $W$ be a finite real reflection group of rank $n$, let $3\leq k\leq n$, and choose a $0$-cell $\sigma_0$ of $\operatorname{Perm}_k(W)$.
  Put $P=\Fc_k(W)$.
  Then $H_i^\square(P)=0$ for $0<i<k-2$.
  Moreover, the discrete Hurewicz homomorphism induces the following isomorphisms:
  \begin{equation*}
    \begin{aligned}
      h_{k-2}^D\colon \pi_{k-2}^D(P,\sigma_0)
       & \xrightarrow{\cong} H_{k-2}^\square(P)
       &                                        & (k\geq4), \\
      \overline{h}_1^D\colon \pi_1^D(P,\sigma_0)_{\mathrm{ab}}
       & \xrightarrow{\cong} H_1^\square(P)
       &                                        & (k=3).
    \end{aligned}
  \end{equation*}
\end{cor}
\begin{proof}
  Recall that the complement of a finite real subspace arrangement whose members have codimension at least $c\geq2$ is $(c-2)$-connected.
  Indeed, since $V$ is contractible, every map $S^j\to M(\Ac)$ extends to a map $D^{j+1}\to V$.
  For $0\leq j\leq c-2$, general position allows us to choose the extension to avoid every $L\in\Ac$, since $j+1-\operatorname{codim}_V L\leq j+1-c<0$.
  Since every member of $\Wc_{n,k}(W)$ has codimension $k-1$, its complement is $(k-3)$-connected.
  Hence $\lvert\Kc(\Fc_k(W))\rvert$ is also $(k-3)$-connected.
  The assertions now follow from Corollary~\ref{cor:discrete-hurewicz}.
\end{proof}

\begin{ex}
  Let $W$ be of type $A_3$ and let $k=3$.
  Choose a vertex $\sigma_0$ of $\operatorname{Perm}_3(W)$.
  As described in Example~\ref{ex:W-permutahedra}, the complex $\operatorname{Perm}_3(W)$ has 24 vertices, 36 edges, and six square faces.
  Each square has an edge contained in no other two-dimensional cell.
  Collapsing each square across one such edge leaves a connected graph with 24 vertices and 30 edges.
  Hence
  \begin{equation*}
    \operatorname{Perm}_3(W)\simeq\bigvee^7 S^1.
  \end{equation*}
  Corollary~\ref{cor:k-parabolic-face-poset} therefore gives $\pi_1^D(\Fc_3(W),\sigma_0)\cong F_7$, $\pi_q^D(\Fc_3(W),\sigma_0)=0$ $(q\ge2)$, and $H_1^\square(\Fc_3(W))\cong\Zb^7$.
  Here $F_7$ denotes the free group of rank seven.
\end{ex}

\begin{rem}\label{rem:in-closed-cover}
  Note that the nerve theorem for in-closed covers~\cite[Proposition~4.0.7]{EIXYZ26} gives a direct proof of $\lvert C(\Fc_k(W))\rvert\simeq\operatorname{Perm}_k(W)$.
  Indeed, let $\sigma_1,\ldots,\sigma_m$ be the maximal faces of $\operatorname{Perm}_k(W)$.
  The principal lower sets $U_i=\{\tau\in\Fc_k(W)\mid\tau\leq\sigma_i\}$ form an in-closed cover of $G_{\Fc_k(W)}$.
  Every nonempty intersection of the $U_i$ has a greatest element and hence has a contractible cubical nerve.
  On the other hand, the closed faces $\overline{\sigma}_1,\ldots,\overline{\sigma}_m$ cover $\operatorname{Perm}_k(W)$, and every nonempty intersection is convex.
  The two covers have the same nerve, so the assertion follows by applying the nerve theorem to each cover.
\end{rem}

\section*{Acknowledgments}
The author would like to thank Daisuke Kishimoto for helpful comments on the manuscript, particularly on the relationship with the discrete homotopy theory of cubical sets, which led to Proposition~\ref{prop:KT-comparison}.
The author also thanks Sergei Ivanov for bringing~\cite{EIXYZ26} to his attention and for pointing out the argument in Remark~\ref{rem:in-closed-cover}.

The author was supported by JSPS KAKENHI Grant Number JP24K16926 and JSPS Bilateral Program Grant Number JPJSBP120256504.

\section*{AI disclosure}
The author used OpenAI's ChatGPT to identify relevant literature, including the work of Larose and Tardif~\cite{LT04}, which helped motivate this project.
ChatGPT was also used to discuss mathematical arguments, assist in preparing TikZ figures, and improve the English and presentation of the manuscript.
The author takes full responsibility for the content of this paper.

\bibliographystyle{amsalpha}
\bibliography{poset_htpy_hlgy}
\enlargethispage{2\baselineskip}

\end{document}